\documentclass[11pt,a4paper]{amsart}
\usepackage[margin=2.8cm]{geometry}
\usepackage{enumitem}
\usepackage{amsmath}
\usepackage{amssymb}
\usepackage{amsthm}
\usepackage{url}
\usepackage{longtable,array}
\newtheorem{thm}{Theorem}[section]
\newtheorem{lemma}[thm]{Lemma}
\newtheorem{cor}[thm]{Corollary}
\newtheorem{prop}[thm]{Proposition}
\newtheorem*{thmA}{Theorem A}
\newtheorem*{thmB}{Theorem B}
\newtheorem*{thmC}{Theorem C}
\theoremstyle{definition}

\theoremstyle{remark}
\newtheorem{remark}[thm]{Remark}
\newtheorem{question}[thm]{Question}
\numberwithin{equation}{section}

\DeclareMathOperator{\PSl}{PSL}

\DeclareMathOperator{\Nrd}{Nrd}

\DeclareMathOperator{\vol}{vol}
\newcommand{\CC}{\mathbb C}
\newcommand{\PP}{\mathbb P}
\newcommand{\QQ}{\mathbb Q}
\newcommand{\RR}{\mathbb R}
\newcommand{\ZZ}{\mathbb Z}
\newcommand{\HH}{\mathbb H}
\newcommand{\pP}{\mathfrak p}
\newcommand{\oO}{\mathfrak o}
\newcommand{\OO}{\mathcal O}
\newcommand{\DQ}{\mathfrak D_Q}

\begin{document}
\title{Quaternionic Shimura surfaces of non-general type}
\author{Amir D\v{z}ambi\'c and Zeynab Ebrahimi}
\date{}

\begin{abstract}
\noindent Let $K$ be a real quadratic field, $Q$ a totally indefinite division quaternion
algebra over $K$ and $\OO$ a maximal order of $Q$. The norm one group $\Gamma$ of $\OO$ and
the group $\Gamma^+$ of units of $\OO$ with totally positive reduced norm act on
$\HH\times\HH$ with compact quotients. We show that the minimal resolutions of these
quotients are of general type with the exception of at most $14$ surfaces, which we list
explicitly. At least four of them are not of general type, and three of them are minimal
properly elliptic surfaces. Moreover, we determine all quotients whose minimal resolution
has geometric genus $p_g=0$. They give $19$ pairwise non-biholomorphic quotients, and
numerical computations indicate that two of them are rational.
\end{abstract}
\subjclass[2020]{Primary 14G35; Secondary 14J29, 11R52, 11F41, 14J27, 14E08}
\maketitle

\section{Introduction}\label{sec:intro}

Let $K$ be a real quadratic field, $\mathfrak o$ its ring of integers, $Q$ a division quaternion algebra over $K$ which is
split at both infinite places (such $Q$ is also called totally indefinite), and $\OO\subset Q$ a maximal order. Further we denote by $\text{Nrd}$ the reduced norm on $Q$.
The two real embeddings of $K$ give an embedding $Q\hookrightarrow\mathrm{Mat}_2(\RR)^2$, under
which the norm one group $\Gamma_{\mathcal O}=\OO^{(1)}/\{\pm1\}$ and the projectivised group
$\Gamma^+_{\mathcal O}=\{\gamma\in \mathcal O^{\ast}\mid \text{Nrd}(\gamma)\ \text{is totally positive}\}/\mathfrak o^{\ast}$ of units of
$\OO$ with totally positive reduced norm become irreducible co-compact
lattices in $\PSl_2(\RR)^2$. We remark that $\Gamma_{\mathcal O}$ is a subgroup of $\Gamma_{\mathcal O}^+$ of index at most $2$. In fact, $\Gamma_{\mathcal O}=\Gamma_{\mathcal O}^+$ when the fundamental unit $\varepsilon_K$ of $\mathfrak o$ has negative norm and $[\Gamma_{\mathcal O}^+:\Gamma_{\mathcal O}]=2$ otherwise. In order to keep the notation simple we will shortly write $\Gamma$ for $\Gamma_{\mathcal O}$ and $\Gamma^+$ for $\Gamma_{\mathcal O}^+$, keeping in mind that the groups depend on the choice of $\mathcal O$ (see also Remark~\ref{rem:type}). As lattices in $\text{PSL}_2(\mathbb R)^2$ the groups $\Gamma$ and $\Gamma^+$ act properly discontinuously on the product $\mathbb H^2=\mathbb H\times \mathbb H$ of two copies of the complex upper half plane $\mathbb H$. For $\Lambda\in\{\Gamma,\Gamma^+\}$ the quotient $X_\Lambda=\Lambda\backslash\HH^2$ is a
normal projective surface with finitely many cyclic quotient singularities. Let $Y_\Lambda$
denote its minimal resolution. If the group has to be specified, we write shortly
$X=X_\Gamma$, $X^+=X_{\Gamma^+}$, $Y=Y_\Gamma$ and $Y^+=Y_{\Gamma^+}$. These surfaces are
the compact analogues of the Hilbert modular surfaces, which arise from
$Q=\mathrm{Mat}_2(K)$ and $\mathcal O=\text{Mat}_2(\mathfrak o)$.

The classification of Hilbert modular surfaces (or more precisely their compactifications) up to birational equivalence is well-known and due to Hirzebruch, Hirzebruch-Van de Ven and Hirzebruch-Zagier \cite{MR393045, MR364262, MR480356}. Up to finitely many exceptions Hilbert modular surfaces are of general type, and the exceptional cases are known explicitly. In particular the Hilbert modular surfaces that are rational are known. For the
compact quotients much less seems to be known. In \cite{Shavel} Shavel computed their
numerical invariants in the torsion free case and found among them the first examples of 
\emph{fake quadrics}, i.e.~surfaces 
of general type with $p_g=0$ and $K^2=8$. In \cite{Granath} Granath studied specific
examples over $K=\mathbb Q(\sqrt{13})$ and determined the Kodaira dimension. Fake quadrics 
commensurable with groups $\Gamma_{\mathcal O}$ have been constructed in \cite{FakeQuadrics}.

In this paper we ask which of the surfaces $Y_\Lambda$ can be rational or, more generally, are
not of general type. By a theorem of Matsushima and Shimura, $q(Y_\Lambda)=0$, so the arithmetic
genus $\chi(Y_\Lambda)=1+p_g(Y_\Lambda)$ is at least $1$. It is a birational invariant, and
$\chi(\PP^2)=1$. If $\chi(Y_\Lambda)\ge2$, then $p_g\ge1$ and $Y_\Lambda$ has non-negative Kodaira
dimension. The first step is therefore to determine the surfaces with $\chi=1$. We do this
for both groups $\Gamma$ and $\Gamma^+$. 
For a rational prime $\ell$ which is split or ramified in $K$ we write $\pP_\ell$ (and
$\pP_\ell'$) for the prime ideals of $K$ above $\ell$ and $(\ell)$ for the
prime ideal $\ell\oO$ if $\ell$ is inert. The image $\DQ'$ of $\DQ$
under the non-trivial automorphism of $K$ is called the conjugate of $\DQ$. We note that $\DQ$ and $\DQ'$
give biholomorphic surfaces (see Section~\ref{sec:setup}), and we list discriminants only up to
conjugation. 

\begin{thmA}
Let $K=\QQ(\sqrt m)$ be real quadratic and $\DQ$ the reduced discriminant of $Q$.
\begin{enumerate}
\item $\chi(Y^+)=1$ in exactly the following $16$ cases (up to conjugation of $\DQ$):
\begin{center}
\begin{tabular}{ll}
$m=2$, & $\DQ=$\ $\pP_2(3)$, $\pP_2(5)$, $\pP_2\pP_7$\\
$m=3$, & $\DQ=$\ $\pP_2\pP_3$, $\pP_2(5)$, $\pP_2\pP_{13}$, $\pP_3\pP_{13}$\\
$m=5$, & $\DQ=$\ $(2)\pP_5$, $(2)\pP_{11}$\\
$m=6$, & $\DQ=$\ $\pP_2\pP_3$, $\pP_3\pP_5$\\
$m=7$, & $\DQ=$\ $\pP_2\pP_3$\\
$m=13$, & $\DQ=$\ $(2)\pP_3$\\
$m=21$, & $\DQ=$\ $(2)\pP_3$, $(2)\pP_5$\\
$m=33$, & $\DQ=$\ $\pP_2\pP_3$
\end{tabular}
\end{center}
\item $\chi(Y)=1$ in exactly the following $9$ cases:
\begin{center}
\begin{tabular}{ll}
$m=2$, & $\DQ=$\ $\pP_2(3)$, $\pP_2(5)$, $\pP_2\pP_7$\\
$m=3$, &$\DQ=$\ $\pP_2\pP_3$, $\pP_2\pP_{13}$\\
$m=5$, & $\DQ=$\ $(2)\pP_5$, $(2)\pP_{11}$\\
$m=6$, & $\DQ=$\ $\pP_2\pP_3$\\
$m=13$, & $\DQ=$\ $(2)\pP_3$
\end{tabular}
\end{center}
\item In all other cases $p_g(Y_\Lambda)=\chi(Y_\Lambda)-1\ge1$, so that
  $\kappa(Y_\Lambda)\ge0$ (see Theorem~C).
\end{enumerate}
\end{thmA}
We remark that in the examples $Y^+$ belonging to the pairs
$$
(m,\DQ)=(2,\pP_2(5)), (3,\pP_2(5)), (3,\pP_3\pP_{13}), (6,\pP_3\pP_5), (21,(2)\pP_5)
$$ and $Y$ corresponding to the pair $(m,\DQ)=(3,\pP_2\pP_{13})$ the groups $\Gamma^+$, resp.~$\Gamma$ are torsion-free and the surfaces are fake quadrics. All of these six fake quadrics are known, see \cite{Shavel}, \cite{FakeQuadrics}.
The remaining surfaces of Theorem~A are resolutions of surfaces with elliptic fixed points.

The proof of Theorem~A has three steps. We consider first the surface $Y^+$. 
The arithmetic genus $\chi$ is bounded below by the suitably normalized covolume of $\Gamma^+$, which is an explicit multiple of $\zeta_K(-1)\Phi(\DQ)$, where $\Phi(\DQ)=\prod_{\pP\mid\DQ}(N(\pP)-1)$ ($N(\pP)$ denoting the absolute norm). 
This lower bound exceeds any given constant as soon as the discriminant $D_K$ or the norm $N(\DQ)$ is large enough. 
The condition $\chi\le 1$ leaves $36$ candidates for $(K,\DQ)$ (Proposition~\ref{prop:chi-large},
Corollary~\ref{cor:candidates}). Secondly we compute $\chi(Y^+)$ for
these candidates: it is again the normalized volume plus local contributions of the elliptic
points, whose numbers and types are determined by the optimal embeddings of orders of CM
extensions of $K$ into $\OO$ (Proposition~\ref{prop:orbits}, \eqref{eq:chi-ell}, see also Remark~\ref{rem:checks}). 
Lastly, $\chi(Y)$ is obtained from $\chi(Y^+)$ by
counting the elliptic points of $\Gamma^+$ whose stabilizer is not contained in $\Gamma$
(Proposition~\ref{prop:comparison}).

For the surfaces of Theorem~A we have $q=p_g=0$, so by Castelnuovo's criterion they are
rational if and only if the second plurigenus $P_2$ vanishes. Since the canonical divisor
of $X_\Lambda$ is ample, the Riemann--Roch theorem on the minimal resolution gives the lower
bound $P_r(Y_\Lambda)\ge\chi(Y_\Lambda)+\binom r2K_{Y_\Lambda}^2$, where $K_{Y_\Lambda}^2$ is
computed from the types of the elliptic points. The $\Lambda$-invariant bicanonical forms on $\HH^2$
are the cusp forms of weight $(4,4)$ for $\Lambda$, whose dimension is given by Shimizu's formula (see
\cite{MR145106}). This gives an upper bound for $P_2$ (Lemma~\ref{lem:plurigenera}). These bounds
suffice in most cases.

\begin{thmB}
Let $Y_\Lambda$ be one of the $25$ cases of Theorem~A.
\begin{enumerate}
\item If $(m,\DQ)\neq(3,\pP_2\pP_3)$, then $P_2(Y_\Lambda)\ge1$; hence $Y_\Lambda$ is not rational.
\item $Y_\Lambda$ is of general type except possibly in the following cases:
  $(2,\pP_2\pP_7)$, where $\Gamma=\Gamma^+$, and $(6,\pP_2\pP_3)$ for $\Gamma^+$, where
  $\kappa\ge0$; $(5,(2)\pP_5)$, where $P_2=1$ and $\kappa\in\{0,1\}$; and
  $(3,\pP_2\pP_3)$ for both groups (see Theorem~C for a sharper statement).
\item For $\Gamma^+$ and $(m,\DQ)=(3,\pP_2\pP_3)$ the surface $Y^+$ is not of general type:
  it is rational or a blow up (in $4$ points) of a surface of Kodaira dimension $0$ or $1$.
\end{enumerate}
\end{thmB}
Numerical computations indicate that both surfaces with $(m,\DQ)=(3,\pP_2\pP_3)$,
for $\Gamma^+$ and for $\Gamma$, are rational (see Remark~\ref{rem:rational}).
For $\chi\ge2$ the question is whether $Y_\Lambda$ is of general type. By the
Riemann--Roch argument mentioned above, this is the case as soon as $K^2_{Y_\Lambda}>0$ 
(as then $P_r$ grows quadratically in $r$). Noether's formula yields an explicit expression
for the self-intersection number $K_{Y_\Lambda}^2$: if $s_p$
denotes the number of exceptional curves of $Y_\Lambda\to X_\Lambda$ over the elliptic
point $p$, then $K^2_{Y_\Lambda}=8\chi(Y_\Lambda)-\sum_ps_p$, which is $2\vol(\Lambda)$ plus a
sum of local terms at the elliptic points. The volume grows like $D_K^{3/2}\Phi(\DQ)$, whereas the
number of elliptic points is essentially a product of two class numbers of imaginary
quadratic fields, at most of order $2^{\omega(\DQ)}D_K^{1/2+o(1)}$, where $\omega(\DQ)$ denotes the number of 
prime factors of $\DQ$. 
Making this explicit and checking the remaining finitely many
cases by computer we obtain:

\begin{thmC}
Let $\Lambda\in\{\Gamma,\Gamma^+\}$. Up to conjugation of $\DQ$, there are exactly $14$ surfaces
$Y_\Lambda$ with $K^2_{Y_\Lambda}\le0$, listed in Table~\ref{tab:K2}. All other surfaces
$Y_\Lambda$ are of general type. Of the $14$ surfaces, five have $\chi=1$. These are the
exceptional cases of Theorem~B(2). Among them, $(5,(2)\pP_5)$ is a minimal properly elliptic
surface, and $\kappa\in\{1,2\}$ for $(2,\pP_2\pP_7)$ and for $(6,\pP_2\pP_3)$ with $\Gamma^+$.
The other nine have $\chi\ge2$, so $\kappa\ge0$. Six of
them have $\kappa\ge1$, and two of them, for $(m,\DQ)=(5,(2)(3))$ and $(17,\pP_2\pP_2')$, are
minimal properly elliptic surfaces, i.e.\ $\kappa=1$.
\end{thmC}

Consequently at least four and at most $14$ of the surfaces $Y_\Lambda$ are not of general
type, and Theorem~C reduces the classification of the surfaces $Y_\Lambda$ of non-general type
to the $14$ surfaces of Table~\ref{tab:K2}. Theorem~A is independent of this and gives the
complete list of the surfaces with $p_g=0$.

The paper is organized as follows. In section~\ref{sec:setup} we recall some basic properties of the groups $\Gamma$ and $\Gamma^+$ and their
elliptic points. In section~\ref{sec:chi} we recall the formulas for $\chi$.
Theorem A is proved in sections~\ref{sec:volume}--\ref{sec:computation}, and in
section~\ref{sec:P2} we present the proof of Theorem~B. Theorem~C is proved in
section~\ref{sec:K2}. In section~\ref{sec:questions} we comment on the rationality question for two
of the examples mentioned above and on a numerical method for the remaining cases of
Table~\ref{tab:K2}, and collect some open questions that naturally arise and will be treated in forthcoming papers.
All computations can be reproduced with the SageMath package
described in section~\ref{sec:computation}.

\medskip
\textbf{Declaration:} Parts of this work were carried out with the assistance of the AI system Claude (Anthropic, model Claude Opus 5.5). It helped implement and test the package qshimura, carried out the computations including the certification of class groups, helped us find and correct errors in earlier versions of the code (including an inaccuracy in \cite{VignerasEnseign}, see also Remark~\ref{rem:checks}), and suggested revisions of some technical details and the exposition. All mathematical arguments and computational results were verified by the authors, who are solely responsible for the content of this paper.

\section{Quaternionic Shimura surfaces}\label{sec:setup}

Let $K=\QQ(\sqrt m)$ be a real quadratic field and let $D_K$ denote its discriminant. As before let
$\oO=\oO_K$ be the ring of integers in $K$, and $\varepsilon_K$ be a
fundamental unit. Let $\oO^*_+$ be the group of totally positive units and
$u=[\oO^*_+:\oO^{*2}]$. Thus $u=2$ iff $N(\varepsilon_K)=+1$. In this case let $\varepsilon$
denote the totally positive fundamental unit. Further let $h_K$ be the class number of $K$
and $h_K^+$ the narrow class number. We have $h_K^+=u\,h_K$.

Let $Q$ be a totally indefinite division quaternion algebra over $K$ with reduced
discriminant $\DQ$, the product of an even number of prime ideals. Since $Q$ is assumed to be a 
division algebra we have $\DQ\neq (1)$. For an ideal $\mathfrak a$ of $\oO$ we write
$N(\mathfrak a)=\#(\oO/\mathfrak a)$ for its absolute norm. Thus
$N(\DQ)=\prod_{\pP\mid\DQ}N(\pP)$. Let $\OO\subset Q$ be a maximal order. As before
\[
  \Gamma=\{x\in\OO^*\mid\Nrd(x)\in\oO^{*2}\}/\oO^*=\OO^{(1)}/\{\pm1\},\qquad
  \Gamma^+=\{x\in\OO^*\mid\Nrd(x)\in\oO^*_+\}/\oO^*,
\]
which we will consider as subgroups of $\PSl_2(\RR)^2$. They are irreducible co-compact lattices
(see \cite[Ch.~IV, Th\'eor\`eme~1.1]{VignerasLNM}) and $\Gamma^+$ contains
$\Gamma$ with finite index by the following lemma.

\begin{lemma}\label{lem:index2}
$x\mapsto\Nrd(x)$ induces an isomorphism $\Gamma^+/\Gamma\cong\oO^*_+/\oO^{*2}$; in particular
$[\Gamma^+:\Gamma]=u$.
\end{lemma}

\begin{proof}
If $\Nrd(x)=v^2$, $v\in\oO^*$, then $v^{-1}x\in\OO^{(1)}$. Surjectivity follows from
Eichler's norm theorem $\Nrd(\OO^*)=\oO^*$ \cite[Ch.~III, Corollaire~5.9]{VignerasLNM}.
\end{proof}

Statements that hold for both groups are formulated
for $\Lambda\in\{\Gamma,\Gamma^+\}$, with $u_\Lambda=[\Lambda:\Gamma]$, i.e.\ $u_\Gamma=1$, $u_{\Gamma^+}=u$.
As in the introduction, $X_\Lambda=\Lambda\backslash\HH^2$, $Y_\Lambda$ is its minimal
resolution, and $X$ resp. $X^+$, $Y$ resp. $Y^+$ stand for $X_\Lambda$ and $Y_\Lambda$ with $\Lambda=\Gamma$ resp. $\Lambda=\Gamma^+$.

Let $x\mapsto x'$ be the non-trivial automorphism of $K$. For $\DQ=\prod\pP$ we call
$\DQ'=\prod\pP'$ the \emph{conjugate} of $\DQ$. The quaternion algebra $Q'=Q\otimes_{K,'}K$ has
reduced discriminant $\DQ'$, and $\OO$ gives a maximal order of $Q'$. The two real embeddings
of $K$ are interchanged by $x\mapsto x'$, so under the embedding of $Q'$ into
$\mathrm{Mat}_2(\RR)^2$ the image of this order is the image of $\OO$ with the two factors
interchanged. Hence $(z_1,z_2)\mapsto(z_2,z_1)$ induces biholomorphic maps between the surfaces
$X_\Lambda$ for $\DQ$ and for $\DQ'$, and we list discriminants only up to conjugation.
\begin{remark}\label{rem:type}
Since $Q$ is totally indefinite, its maximal orders form
\[
  t(Q) = \bigl[\mathrm{Cl}_K : \mathrm{Cl}_K^2\,\langle [\mathfrak p] : \mathfrak p \mid \DQ\rangle\bigr]
\]
conjugacy classes under $Q^*$ (the number $t(Q)$ is called the type number, see \cite[Ch.~III, Th\'eor\`eme~5.7 and Corollaire~5.7]{VignerasLNM}).
Conjugation by $x \in Q^*$ induces a biholomorphism
$X_{\Lambda_{\mathcal O}} \cong X_{\Lambda_{x\mathcal O x^{-1}}}$
if $\operatorname{Nrd}(x)$ is totally positive. If $\operatorname{Nrd}(x)$ has mixed signs, it still does so
after replacing $x$ by $xn$, where $n$ is an element of the normalizer of $\mathcal O$ whose reduced norm has mixed signs,
and, if $\operatorname{Nrd}(xn)$ is totally negative, by $xny$ with $y\in\OO^*$, $\Nrd(y)=-1$
(which exists by Eichler's norm theorem, see the proof of Lemma~\ref{lem:index2}).
Hence, if $t(Q) = 1$ and such an $n$ exists, $X_\Lambda$ depends up to biholomorphism only on $\Lambda$
and on $(K, \DQ)$, with $\DQ$ up to conjugation.
Conversely, a biholomorphism $X_\Lambda\cong X_{\Lambda'}$ lifts to an automorphism of
$\HH^2$ that conjugates $\Lambda$ to $\Lambda'$, so $X_\Lambda$ determines $\Lambda$
(up to conjugation in $\mathrm{Aut}(\HH^2)$) and $(K,\DQ)$ up to conjugation of $\DQ$.
If $u=2$, the groups $\Gamma$ and $\Gamma^+$ are distinguished by their volumes.
If $\DQ$ is divisible by primes $\pP$, $\mathfrak q$ above two distinct rational primes that split in $K$,
then $\pP\mathfrak q$ and $\pP\mathfrak q'$ are not conjugate. The corresponding algebras are
not isomorphic, even up to the Galois action, so the surfaces are not biholomorphic. 
\end{remark}

\subsection*{Elliptic points}
For $\lambda\in\Lambda\subset\PSl_2(\RR)^2$ we write $\lambda=(\lambda_1,\lambda_2)$. The
components $\lambda_j\in\PSl_2(\RR)$ are the images of $\lambda$ under the two real
embeddings of $K$, and they act on $\HH$ by $\lambda_j(x)=(a_jx+b_j)/(c_jx+d_j)$ for
$\lambda_j=\pm\left(\begin{smallmatrix}a_j&b_j\\c_j&d_j\end{smallmatrix}\right)$. Both
projections $\Lambda\to\PSl_2(\RR)$, $\lambda\mapsto\lambda_j$, are injective, since they
come from embeddings of $Q$ into $\mathrm{Mat}_2(\RR)$. Hence for an element
$\lambda\in\Lambda$ of finite order $\neq1$ both components $\lambda_j$ are elliptic and
$\neq1$, so each has a unique fixed point $z_j\in\HH$, and $z=(z_1,z_2)$ is the unique fixed
point of $\lambda$ in $\HH^2$. The stabilizer $\Lambda_z$ is finite, as $\Lambda$ acts
properly discontinuously, and cyclic, as it embeds into the stabilizer of $z_1$ in
$\PSl_2(\RR)$, which is isomorphic to the circle group. For $\lambda\in\Lambda_z$ the numbers
\[
  \alpha_j(\lambda) = \frac{d\lambda_j}{dz}(z_j) = \frac{1}{(c_j z_j + d_j)^2} \qquad (j = 1,2),
\]
where $\frac{d\lambda_j}{dz}$ is the derivative of $x \mapsto \lambda_j(x)$, are called the
\emph{rotation factors} of $\lambda$ at $z$. To see that this name is justified, let
$C_j(x)=(x-z_j)/(x-\bar z_j)$ be the Cayley transform, which maps $\HH$ biholomorphically
onto the unit disc and $z_j$ to $0$. The automorphism $C_j\circ\lambda_j\circ C_j^{-1}$ of
the disc fixes $0$, so it is a rotation $t\mapsto\alpha t$ with $|\alpha|=1$, 
and by the chain rule $\alpha = \frac{d\lambda_j}{dz}(z_j) = \alpha_j(\lambda)$. Hence, 
in the local coordinates $t_j=C_j(x_j)$ of $\HH^2$ around $z$, an element $\lambda\in\Lambda_z$ acts linearly by
\begin{equation}\label{eq:rotation}
  (t_1,t_2)\longmapsto\bigl(\alpha_1(\lambda)t_1,\ \alpha_2(\lambda)t_2\bigr).
\end{equation}
In particular $\lambda\mapsto\alpha_j(\lambda)$ is a homomorphism from $\Lambda_z$ to the
unit circle, and $\alpha_j(\lambda)=1$ only if $\lambda_j=1$. Since both projections
are injective, for a generator $\lambda$
of $\Lambda_z$ of order $w$ both $\alpha_j(\lambda)$ are primitive $w$-th roots of unity.
There is a unique generator with $\alpha_1(\lambda)=\zeta=e^{2\pi i/w}$. Then
$\alpha_2(\lambda)=\zeta^q$ with $\gcd(q,w)=1$, and we say that $z$ is of \emph{type}
$(w;1,q)$. Here $q$ is determined modulo $w$, and $(w;1,q)$ and $(w;1,q')$ with
$qq'\equiv1\bmod w$ describe the same singularity (after interchanging the coordinates).

By \eqref{eq:rotation}, the image of $z$ in $X_\Lambda$ is a cyclic quotient singularity of
type $(w;1,q)$, i.e.\ isomorphic to $(\CC^2/\mu_w,0)$ with $\mu_w$ denoting the group of $w$-th roots of 
unity and $\zeta\in\mu_w$ acting by
$(t_1,t_2)\mapsto(\zeta t_1,\zeta^qt_2)$: since $\Lambda$ acts properly discontinuously, a
neighbourhood of the image of $z$ in $X_\Lambda$ is isomorphic to a neighbourhood of $0$ in
$\CC^2/\Lambda_z$.
We write $\sigma_1,\sigma_2$ for the real embeddings of $K$ and also for the induced
embeddings $\sigma_j\colon Q \to Q\otimes_{K,\sigma_j}\mathbb R \cong \mathrm{Mat}_2(\mathbb R)$,
so that $\lambda_j = \sigma_j(\lambda)$.
Recall that every element $\neq1$ of finite order in $\Lambda$ generates a subfield of
$Q$ which is a totally imaginary quadratic extension of $K$, i.e.\ a CM extension of $K$.
The following lemma describes the rotation factors in terms of the corresponding CM
extension.
\begin{lemma}\label{lem:rotation}
Let $g \in \mathrm{GL}_2^+(\mathbb R)$ be elliptic with fixed point $z_0 \in \mathbb H$. Then 
$(z_0,1)^t$ is an eigenvector of $g$. If $\mu$ is its eigenvalue,
the rotation factor of $g$ at $z_0$ is $\frac{dg}{dz}(z_0) = \bar\mu/\mu$.

Consequently, let $L$ be a CM extension of $K$ with an embedding $\phi\colon L \to Q$,
let $\beta \in L\setminus K$ and let $z = (z_1,z_2)$ be the fixed point of $\phi(\beta)$.
Then for $j = 1,2$ there is a unique complex embedding $\tau_j\colon L \to \mathbb C$
above $\sigma_j$ such that $\sigma_j(\phi(x))\,(z_j,1)^t = \tau_j(x)\,(z_j,1)^t$ for all
$x \in L$, and the rotation factors of $\phi(\beta)$ at $z$ are
$\tau_j(\bar\beta)/\tau_j(\beta)$, $j = 1,2$.
\end{lemma}

\begin{proof}
For $g = \begin{pmatrix} a & b\\ c & d\end{pmatrix}$ we have
$g\binom{z_0}{1} = \binom{az_0+b}{cz_0+d} = (cz_0+d)\binom{gz_0}{1} = (cz_0+d)\binom{z_0}{1}$,
so $\mu = cz_0+d$. The other eigenvalue is $\bar\mu$, $\det g = \mu\bar\mu$
and $\frac{dg}{dz}(z_0) = \det g/(cz_0+d)^2 = \bar\mu/\mu$.

For the second statement, $\sigma_j(\phi(L))$ is contained in the $\mathbb R$-algebra
generated by $\sigma_j(\phi(\beta))$, since $L = K(\beta)$. Hence every
$\sigma_j(\phi(x))$, $x \in L$, has the eigenvector $(z_j,1)^t$, and its eigenvalue
$\tau_j(x)$ defines a ring homomorphism $\tau_j\colon L \to \mathbb C$ extending $\sigma_j$.
The other eigenvalue of $\sigma_j(\phi(x))$ is $\overline{\tau_j(x)} = \tau_j(\bar x)$,
as complex conjugation induces the non-trivial automorphism of the CM extension $L/K$.
Finally $\det \sigma_j(\phi(\beta)) = \sigma_j(N_{L/K}(\beta)) > 0$, since $N_{L/K}(\beta)$
is totally positive, and the eigenvalues are non-real, as $\beta \notin K$. The first part,
applied to $g = \sigma_j(\phi(\beta))$ and $\mu = \tau_j(\beta)$, gives the claim.
\end{proof}
An explicit formula for the rotation factors in terms of $\mathrm{Tr}_{L/K}(\beta)$,
$N_{L/K}(\beta)$ and the sign of the lower left entry of $\sigma_j(\phi(\beta))$ is given in
\cite[\S1]{Schneider2}.


Replacing $\phi$ by $\phi\circ{}^-$ replaces both $\tau_j$ by their conjugates and the
rotation factors by their inverses, which does not change the type. If $(w;1,q)$ is the
type for $(\tau_1,\tau_2)$, then $(\bar\tau_1,\tau_2)$ gives $(w;1,-q)$. Which of the two
occurs at a given elliptic point depends on the embedding.

Let $z$ be an elliptic point and $\gamma$ a generator of $\Lambda_z$, represented by a unit
of $\mathcal O$. Then $L = K(\gamma)$ is a CM extension of $K$, and $O = L \cap \mathcal O$ is an
$\mathfrak o$-order of $L$. Thus the inclusion $O\subset\mathcal O$ is what is commonly called an optimal embedding,
i.e.\ it is induced by an embedding $\phi\colon L\to Q$ with
$\phi(L)\cap\mathcal O=\phi(O)$.
Every $\mathfrak o$-order of $L$ is of the form $O = \mathfrak o + \mathfrak f\,\mathfrak o_L$
for a unique integral ideal $\mathfrak f$ of $K$, the conductor of $O$
\cite[\S 4, Satz 4]{Prestel}.
Moreover $\Lambda_z=O^*_\Lambda/\oO^*$ \cite[\S4]{Vigneras76}, where $O^*_{\Gamma^+}=O^*$ (all
units of $L$ have totally positive norm) and $O^*_\Gamma$ is the group of units of $O$ with
norm in $\oO^{*2}$. Thus $[O^*:O^*_\Gamma]=\iota(O)$, where
$\iota(O)=[N_{L/K}(O^*):\oO^{*2}]\in\{1,2\}$ is called the \emph{unit index} of $O$
\cite[(4)]{VignerasEnseign}. Put $w_\Lambda(O)=[O^*_\Lambda:\oO^*]$ and $w(O)=w_{\Gamma^+}(O)$, so 
that $w_\Gamma(O)=w(O)/\iota(O)$.
If $z$ is the fixed point of $\phi(L^*)$, then $\lambda z$ is the fixed point of
$\lambda\phi(L^*)\lambda^{-1}$ for $\lambda\in\Lambda$. So the $\Lambda$-orbits of
elliptic points correspond, up to complex conjugation on $L$, to the
$\Lambda$-conjugacy classes of optimal embeddings of CM orders $O$ with
$w_\Lambda(O)>1$.
The number of such optimal embeddings has been determined by Eichler, see
\cite[Ch.~III, \S5]{VignerasLNM}, \cite[\S4]{Vigneras76} and also \cite[\S2]{Schneider1}.
For $\pP\mid\DQ$ the Eichler symbol is defined as
$\{O/\pP\}=1$ if $\pP\mid\mathfrak f$ and $\{O/\pP\}=(L/\pP)$, where $(L/\pP)$ denotes the Artin symbol, otherwise. Put
\begin{equation}\label{eq:hO}
  E(O)=\prod_{\pP\mid\DQ}\bigl(1-\{O/\pP\}\bigr),\qquad
  h(O)=\frac{h_L\,N(\mathfrak f)}{[\oO_L^*:O^*]}
  \prod_{\pP\mid\mathfrak f}\Bigl(1-\Bigl(\frac{L}{\pP}\Bigr)N(\pP)^{-1}\Bigr).
\end{equation}

\begin{prop}[{\cite[(8), (11)]{Vigneras76}}]\label{prop:orbits}
The number of $\Lambda$-orbits of elliptic points with order $O$ is
\[
  \ell_\Lambda(O)=\frac{2}{u_\Lambda\,[O^*:O^*_\Lambda]}\,\frac{h(O)\,E(O)}{h_K};
\]
in particular $\ell(O):=\ell_{\Gamma^+}(O)=\frac2u\frac{h(O)E(O)}{h_K}$. Among these orbits,
the types $(w;1,q)$ and $(w;1,-q)$ occur equally often, where $w=w_\Lambda(O)$ and
$(w;1,q)$ is the type of a generator of $O^*_\Lambda/\oO^*$ under any embedding
\cite[Proposition, p.~200]{Vigneras76}, see also \cite[Lemma~1.3, Satz~1.4 and 1.10]{Schneider2}.
\end{prop}

\begin{lemma}\label{lem:fields}
Let $L$ be a CM extension of $K$ and $O\supseteq\oO$ an order of $L$ with $w(O)>1$. Then $L$
is one of $K(\sqrt{-1})$, $K(\sqrt{-3})$, $K(\sqrt{-\varepsilon})$ (if $u=2$) and
$\QQ(\zeta_5)$ (if $m=5$).
\end{lemma}

\begin{proof}
Let $v\in O^*\setminus\oO^*$. Then $\xi=v/\bar v$ is a unit of $L$ with absolute value $1$
at all complex places, hence a root of unity, and $\xi\ne1$ as $v\notin K$. If $\xi=-1$,
then $v^2=-v\bar v=-N_{L/K}(v)$ with $N_{L/K}(v)\in\oO^*_+$, so $L=K(\sqrt{-c})$ with
$c\in\oO^*_+$, i.e.\ $c\in\{1,\varepsilon\}$ modulo squares. If $\xi\neq\pm1$, then $L$
contains a root of unity of order $N>2$, so $L\supseteq K(\zeta_N)$ with
$[\QQ(\zeta_N):\QQ]\mid4$. This gives $K(\sqrt{-3})$ ($N=3,6$), $K(\sqrt{-1})$ ($N=4$, and
$N=8,12$, which occur only for $m=2,3$, where $K(\zeta_N)=K(\sqrt{-1})$), and
$\QQ(\zeta_5)$ ($N=5,10$, $m=5$).
\end{proof}


\section{Euler number, volume and arithmetic genus}\label{sec:chi}

We use the volume form $d\mu=(2\pi)^{-2}\frac{dx_1\wedge dy_1}{y_1^2}\wedge\frac{dx_2\wedge dy_2}{y_2^2}$
of \cite{Vigneras76}. For a co-compact lattice $\Lambda\subset\PSl_2(\RR)^2$ the volume
$\vol(\Lambda)$ of a fundamental domain is the orbifold Euler characteristic. If
$a_w(\Lambda)$ is the number of orbits of elliptic points with stabilizer of order $w$,
the Euler number of $X_\Lambda$ is
\begin{equation}\label{eq:euler}
  e(X_\Lambda)=\vol(\Lambda)+\sum_{w\ge2}a_w(\Lambda)\frac{w-1}{w}.
\end{equation}
For $\Lambda\in\{\Gamma,\Gamma^+\}$, Vign\'eras \cite[(2)]{Vigneras76} finds an explicit formula for $\vol(\Lambda)$. With
$\Phi(\DQ)=\prod_{\pP\mid\DQ}(N(\pP)-1)$ we have:
\begin{equation}\label{eq:vol}
  \vol(\Lambda)=\frac{2}{u_\Lambda}\,\zeta_K(-1)\,\Phi(\DQ).
\end{equation}

\begin{thm}[Vign\'eras {\cite[(36), Remarque~2]{Vigneras76}}]\label{thm:vigneras}
For $\Lambda\in\{\Gamma,\Gamma^+\}$
\begin{equation}\label{eq:chi-e}
  \chi(Y_\Lambda)=\tfrac14\,e(X_\Lambda)
  =\frac{\zeta_K(-1)}{2u_\Lambda}\Phi(\DQ)+\frac14\sum_{w\ge2}a_w(\Lambda)\frac{w-1}{w}.
\end{equation}
\end{thm}

\begin{remark}
In \cite[(36)]{Vigneras76} the formula reads
$\chi(Y_\Lambda)=\frac14\bigl(e(X_\Lambda)+s(\Lambda)\bigr)$, where by
\cite[Remarque~1]{Vigneras76} each orbit of elliptic points of type $(w;1,q)$ contributes
\[
  \frac1w\sum_{j=1}^{w-1}\frac{1+\zeta^j}{1-\zeta^j}\cdot
  \frac{1+\zeta^{qj}}{1-\zeta^{qj}}=-4s(q,w),\qquad \zeta=e^{2\pi i/w},
\]
to $s(\Lambda)$. Here $s(q,w)$ is the Dedekind sum (see also
\cite[II, Theorem~4.8]{Freitag90}). For $\Lambda\in\{\Gamma,\Gamma^+\}$ these terms
cancel, as the types $(w;1,q)$ and $(w;1,-q)$ occur equally often
(Proposition~2.4) and since $s(-q,w)=-s(q,w)$. This is the vanishing of $s(\Gamma)$ in
\cite[Remarque~2, p.~207]{Vigneras76}.
\end{remark}

All terms in \eqref{eq:chi-e} are non-negative. In particular $\chi(Y_\Lambda)=1$ iff $e(X_\Lambda)=4$, and
$\Lambda$ is torsion free iff $\chi(Y_\Lambda)$ equals the first term.

Every elliptic orbit has a unique (up to isomorphism) order $O=K(\gamma)\cap\OO$, $\gamma$ a generator of the
stabilizer (Section~\ref{sec:setup}). Hence $a_w(\Lambda)=\sum_{w_\Lambda(O)=w}\ell_\Lambda(O)$,
the sum over the orders $O$ of the fields of Lemma~\ref{lem:fields}, and \eqref{eq:chi-e}
becomes
\begin{equation}\label{eq:chi-ell}
  \chi(Y_\Lambda)=\frac{\zeta_K(-1)}{2u_\Lambda}\Phi(\DQ)
  +\frac14\sum_{w_\Lambda(O)>1}\ell_\Lambda(O)\,\frac{w_\Lambda(O)-1}{w_\Lambda(O)}.
\end{equation}

\begin{lemma}\label{lem:q0}
$q(Y_\Lambda)=0$, hence $\chi(Y_\Lambda)=1+p_g(Y_\Lambda)\ge1$.
\end{lemma}

\begin{proof}
Let $\omega$ be a holomorphic $1$-form on $Y_\Lambda$. Its restriction to the complement of
the exceptional curves, which is isomorphic to $X_{\Lambda}$ without the singular points, pulls 
back to a $\Lambda$-invariant holomorphic $1$-form $\tilde\omega=f_1\,dz_1+f_2\,dz_2$ on 
$\HH^2\setminus E$, where $E$ is the set of elliptic points. Since $\Lambda$ acts properly 
discontinuously, $E$ is discrete and closed, so every $p\in E$ has a ball $B$ around it with 
$B\cap E=\{p\}$. By Hartogs' theorem (applied to $B\setminus\{p\}$, which is connected, $\{p\}$ 
being compact) $f_1,f_2$ extend holomorphically to $B$. Thus $\tilde\omega$ extends to a holomorphic 
$1$-form on $\HH^2$, which is $\Lambda$-invariant, as it is so on the dense set $\HH^2\setminus E$. 
As $Y_\Lambda$ is compact K\"ahler, $\omega$ is closed, hence so is $\tilde\omega$, and $\tilde\omega=dg$ 
with $g$ holomorphic on the contractible space $\HH^2$. 
For $\lambda\in\Lambda$ we have $d(g\circ\lambda)=\lambda^*\tilde\omega=\tilde\omega=dg$,
so $g\circ\lambda=g+c(\lambda)$ with a constant $c(\lambda)$, and
$c\colon\Lambda\to\mathbb C$ is a homomorphism. Hence $c=0$, since
$H^1(\Lambda,\mathbb C)=0$ by Matsushima--Shimura \cite{MatsushimaShimura}.
So $g$ descends to a
holomorphic function on the compact space $X_\Lambda$, hence is constant, and $\omega=0$. Thus
$q(Y_\Lambda)=h^0(\Omega^1_{Y_\Lambda})=0$ and $\chi(Y_\Lambda)=1-q+p_g=1+p_g$.
\end{proof}

\section{Candidates for $\chi=1$}\label{sec:volume}

\begin{prop}\label{prop:chi-large}
Let $\Lambda\in\{\Gamma,\Gamma^+\}$.
\begin{enumerate}
\item We have
  \[
    \chi(Y_\Lambda)\ge\frac{\zeta_K(-1)}{2u_\Lambda}\Phi(\DQ)\ge\frac{D_K^{3/2}N(\DQ)^{1/2}}{1440\,u_\Lambda};
  \]
  in particular $\chi(Y_\Lambda)\ge2$ if $D_K^3N(\DQ)>(1440\,u_\Lambda)^2$.
\item $\chi(Y)\ge2$ if $D_K>80$, and $\chi(Y^+)\ge2$ if $D_K>127$.
\item $\chi(Y_\Lambda)\ge2$ unless $D_K$ is listed in Table~\ref{tab:thresholds} and
  $N(\DQ)\le N_0(D_K,\Lambda)$.
\end{enumerate}
\end{prop}

\begin{proof}
By \eqref{eq:chi-e} all terms in the formula for $\chi(Y_\Lambda)$ are non-negative, so
$\chi(Y_\Lambda)\ge\frac14\vol(\Lambda)=\frac{\zeta_K(-1)}{2u_\Lambda}\Phi(\DQ)$. 
By the functional equation $\zeta_K(-1)=D_K^{3/2}\zeta_K(2)/(4\pi^4)$. Moreover
$\zeta_K(2)=\sum_{\mathfrak a}N(\mathfrak a)^{-2}\geq\sum_{n\geq1}N(n\mathfrak o)^{-2}
=\zeta(4)=\pi^4/90$, so $\zeta_K(-1)\geq D_K^{3/2}/360$.
Since $N(\pP)-1\ge N(\pP)^{1/2}$ for $N(\pP)\ge3$
(equivalently $x^2-x-1\ge0$ for $x=N(\pP)^{1/2}\ge\sqrt3$), and since at most two prime
ideals have norm $2$, each contributing $1=N(\pP)^{1/2}/\sqrt2$, we get
$\Phi(\DQ)\ge N(\DQ)^{1/2}/2$. This gives (1). For (2) use $\Phi(\DQ)\ge1$: then
$\chi(Y_\Lambda)\ge D_K^{3/2}/(720u_\Lambda)$, which is $>1$ for $u_\Lambda=1$ and $D_K>720^{2/3}\approx80.3$,
and for $u_\Lambda=2$ and $D_K>1440^{2/3}\approx127.5$. As $\chi$ is an integer, $\chi\ge2$.
For (3) compute $\zeta_K(-1)$ by Siegel's formula
\[
  \zeta_K(-1)=\frac1{60}\sum_{b\in\ZZ,\,b^2<D_K,\,b\equiv D_K(2)}\sigma_1\Bigl(\frac{D_K-b^2}4\Bigr)
\]

for all $D_K\le127$ and list all $\DQ$ with $\zeta_K(-1)\Phi(\DQ)\leq2u_\Lambda$. Their prime factors
satisfy $\zeta_K(-1)(N(\mathfrak p)-1)\leq2u_\Lambda$. Hence there are only finitely many
such $\DQ$. The largest norm $N(\DQ)$ that occurs is the number $N_0(D_K,\Lambda)$ in
Table~1. For all other $\DQ$ we have $\chi(Y_\Lambda)>1$, hence $\chi(Y_\Lambda)\geq2$,
as $\chi$ is an integer.
\end{proof}

\begin{table}[htbp]
\centering
\begin{tabular}{rcccc}
$D_K$ & $\zeta_K(-1)$ & $N(\varepsilon_K)$ & $N_0(D_K,\Gamma)$ & $N_0(D_K,\Gamma^+)$\\\hline
 5 & $1/30$ & $-1$ & 76 & 76\\
 8 & $1/12$ & $-1$ & 50 & 50\\
12 & $1/6$  & $+1$ & 26 & 50\\
13 & $1/6$  & $-1$ & 12 & 12\\
17 & $1/3$  & $-1$ & 4  & 4\\
21 & $1/3$  & $+1$ & 12 & 21\\
24 & $1/2$  & $+1$ & 10 & 15\\
28 & $2/3$  & $+1$ & 6  & 14\\
33 & $1$    & $+1$ & 6  & 6\\
41 & $4/3$  & $-1$ & 4  & 4\\
57 & $7/3$  & $+1$ & --- & 4\\
60 & $2$    & $+1$ & --- & 6
\end{tabular}
\caption{If $N(\DQ)>N_0(D_K,\Lambda)$ then $\chi(Y_\Lambda)\ge2$. For all other $D_K$,
$\chi(Y_\Lambda)\ge2$ for every $\DQ$.}
\label{tab:thresholds}
\end{table}

\begin{cor}\label{cor:candidates}
If $\chi(Y_\Lambda)=1$, then $\DQ$ is a product of exactly two prime ideals and
$(D_K,\DQ)$ is, up to conjugation of $\DQ$, one of the $36$ pairs of
Table~\ref{tab:candidates} (for $\Gamma$ only those $24$ with $\zeta_K(-1)\Phi(\DQ)\le2$).
\end{cor}

\begin{proof}
By Proposition~\ref{prop:chi-large} we may assume $D_K\le127$ and
$\zeta_K(-1)\Phi(\DQ)\le2u_\Lambda\le4$. If $\DQ$ has at least four prime factors, then
$\Phi(\DQ)$ is at least the product of the four smallest numbers $N(\pP)-1$, $\pP$ a prime
ideal of $K$. For every fundamental discriminant $D_K\le127$ this product times
$\zeta_K(-1)$ is at least $\frac{44}3$, the minimum being attained for $D_K=73$, where $2$
and $3$ split (norms $2,2,3,3$ and $\zeta_K(-1)=\frac{11}3$). Hence $\DQ$ is a product of two
prime ideals. Enumerating all pairs with $\zeta_K(-1)\Phi(\DQ)\le2u_\Lambda$ (function
\texttt{candidates} of the package \texttt{qshimura} \cite{qshimura}) gives
Table~\ref{tab:candidates}.
\end{proof}

\begin{table}[htbp]
\centering\small
\begin{tabular}{rrlccccc}
$m$ & $D_K$ & $\DQ$ & $\frac{\zeta_K(-1)\Phi}{2u}$ & $\chi(Y^+)$ & $b$ & $\chi(Y)$ & $u$\\\hline
 2 &  8 & $\pP_2(3)$ & $1/3$ & 1 & 0 & 1 & 1\\
 2 &  8 & $\pP_2(5)$ & $1$ & 1 & 0 & 1 & 1\\
 2 &  8 & $\pP_2\pP_7$ & $1/4$ & 1 & 0 & 1 & 1\\
 2 &  8 & $\pP_2\pP_{17}$ & $2/3$ & 2 & 0 & 2 & 1\\
 2 &  8 & $\pP_2\pP_{23}$ & $11/12$ & 3 & 0 & 3 & 1\\
 3 & 12 & $\pP_2\pP_3$ & $1/12$ & 1 & 4 & 1 & 2\\
 3 & 12 & $\pP_2(5)$ & $1$ & 1 & 0 & 2 & 2\\
 3 & 12 & $\pP_2\pP_{11}$ & $5/12$ & 2 & 4 & 3 & 2\\
 3 & 12 & $\pP_2\pP_{13}$ & $1/2$ & 1 & 4 & 1 & 2\\
 3 & 12 & $\pP_2\pP_{23}$ & $11/12$ & 3 & 8 & 4 & 2\\
 3 & 12 & $\pP_3\pP_{11}$ & $5/6$ & 3 & 8 & 4 & 2\\
 3 & 12 & $\pP_3\pP_{13}$ & $1$ & 1 & 0 & 2 & 2\\
 5 &  5 & $(2)(3)$ & $2/5$ & 2 & 0 & 2 & 1\\
 5 &  5 & $(2)\pP_5$ & $1/5$ & 1 & 0 & 1 & 1\\
 5 &  5 & $(2)\pP_{11}$ & $1/2$ & 1 & 0 & 1 & 1\\
 5 &  5 & $(2)\pP_{19}$ & $9/10$ & 3 & 0 & 3 & 1\\
 5 &  5 & $(3)\pP_5$ & $8/15$ & 2 & 0 & 2 & 1\\
 5 &  5 & $\pP_5\pP_{11}$ & $2/3$ & 2 & 0 & 2 & 1\\
 6 & 24 & $\pP_2\pP_3$ & $1/4$ & 1 & 4 & 1 & 2\\
 6 & 24 & $\pP_2\pP_5$ & $1/2$ & 2 & 4 & 3 & 2\\
 6 & 24 & $\pP_3\pP_5$ & $1$ & 1 & 0 & 2 & 2\\
 7 & 28 & $\pP_2\pP_3$ & $1/3$ & 1 & 0 & 2 & 2\\
 7 & 28 & $\pP_2\pP_7$ & $1$ & 2 & 8 & 2 & 2\\
 7 & 28 & $\pP_3\pP_3'$ & $2/3$ & 3 & 8 & 4 & 2\\
13 & 13 & $(2)\pP_3$ & $1/2$ & 1 & 0 & 1 & 1\\
13 & 13 & $\pP_3\pP_3'$ & $1/3$ & 2 & 0 & 2 & 1\\
15 & 60 & $\pP_2\pP_3$ & $1$ & 2 & 8 & 2 & 2\\
17 & 17 & $\pP_2\pP_2'$ & $1/6$ & 2 & 0 & 2 & 1\\
21 & 21 & $(2)\pP_3$ & $1/2$ & 1 & 0 & 2 & 2\\
21 & 21 & $(2)\pP_5$ & $1$ & 1 & 0 & 2 & 2\\
21 & 21 & $\pP_3\pP_5$ & $2/3$ & 2 & 8 & 2 & 2\\
21 & 21 & $\pP_3\pP_7$ & $1$ & 2 & 0 & 4 & 2\\
33 & 33 & $\pP_2\pP_2'$ & $1/4$ & 2 & 4 & 3 & 2\\
33 & 33 & $\pP_2\pP_3$ & $1/2$ & 1 & 0 & 2 & 2\\
41 & 41 & $\pP_2\pP_2'$ & $2/3$ & 3 & 0 & 3 & 1\\
57 & 57 & $\pP_2\pP_2'$ & $7/12$ & 3 & 4 & 5 & 2
\end{tabular}
\caption{The candidates of Corollary~\ref{cor:candidates}: volume term for $\Gamma^+$,
$\chi(Y^+)$, $b$ and $\chi(Y)$, computed as in Section~\ref{sec:computation}.}
\label{tab:candidates}
\end{table}

\section{The double cover $X\to X^+$}\label{sec:plus}

Assume $u=2$, since otherwise $\Gamma=\Gamma^+$. Then $\Gamma$ has index $2$ in $\Gamma^+$
(Lemma~\ref{lem:index2}). Since all units of $L$ have totally positive norm,
$\Gamma^+_z=O^*/\oO^*$ for an elliptic point $z$ of $\Gamma^+$ with order $O$.

\begin{lemma}\label{lem:ramified}
Let $z$ be an elliptic point of $\Gamma^+$ of type $(w;1,q)$ with order $O\subset L$, and let
$\eta\in O^*$ represent a generator of the cyclic group $\Gamma^+_z$.
\begin{enumerate}
\item If $\iota(O)=1$, then $\Gamma^+_z\subset\Gamma$, and the $\Gamma^+$-orbit of $z$ is the
  union of two $\Gamma$-orbits, both of type $(w;1,q)$.
\item If $\iota(O)=2$, then $\Gamma_z=\langle\eta^2\rangle$ has index $2$ in
$\Gamma_z^+$ (so $w$ is even), and the $\Gamma^+$-orbit of $z$ is a single
$\Gamma$-orbit, of type $(w/2;1,q)$ (in particular, if $w=2$, then $z$ is not an elliptic point). This case occurs at most for
$L=K(\sqrt{-\varepsilon})$ and, if $2\varepsilon\in K^{*2}$, for $L=K(\sqrt{-1})$.
\end{enumerate}
\end{lemma}

\begin{proof}
By Lemma~\ref{lem:index2} the reduced norm induces a homomorphism
$\Gamma_z^+\to\mathfrak o_+^*/\mathfrak o^{*2}\cong\ZZ/2\ZZ$ with kernel $\Gamma_z$. Since
the class of $\eta$ generates $\Gamma_z^+=O^*/\mathfrak o^*$, we have
$O^*=\langle\eta\rangle\mathfrak o^*$ and hence
$N_{L/K}(O^*)=N_{L/K}(\eta)^{\ZZ}\,\mathfrak o^{*2}$. So $\Gamma_z^+\subset\Gamma$ if and
only if $N_{L/K}(\eta)\in\mathfrak o^{*2}$, i.e.\ if and only if $\iota(O)=1$. Let
$\sigma\in\Gamma^+\setminus\Gamma$, so that $\Gamma^+=\Gamma\cup\Gamma\sigma$.

(1) Let $\iota(O)=1$, so $\Gamma_z^+\subset\Gamma$. Then
$\Gamma^+z=\Gamma z\cup\Gamma\sigma z$, and $\sigma z\notin\Gamma z$, since
$\gamma z=\sigma z$ would give $\gamma^{-1}\sigma\in\Gamma_z^+\setminus\Gamma$. Moreover
$\Gamma_{\sigma z}=\sigma\Gamma_z\sigma^{-1}$, and since $\sigma$ acts componentwise,
$\sigma\lambda\sigma^{-1}$ has at $\sigma z$ the same rotation factors as $\lambda$ at
$z$. So both orbits are of type $(w;1,q)$.

(2) Let $\iota(O)=2$, so $\Gamma_z^+\not\subset\Gamma$. Then the kernel $\Gamma_z$ has
index $2$ in the cyclic group $\Gamma_z^+$, i.e.\ $\Gamma_z=\langle\eta^2\rangle$ and $w$
is even. Moreover $\Gamma^+=\Gamma\,\Gamma_z^+$, so $\Gamma^+z=\Gamma z$, and the
generator $\eta^2$ of $\Gamma_z$ has rotation factors $(\zeta^2,\zeta^{2q})$, i.e.\ $z$
has type $(w/2;1,q)$ for $\Gamma$. As
$N_{L/K}(\eta)\in\oO^*_+\setminus\oO^{*2}=\varepsilon\oO^{*2}$, we may replace $\eta$ by
$v^{-1}\eta$, $v\in\oO^*$, and get $\eta\bar\eta=\varepsilon$. 
As in the proof of Lemma~\ref{lem:fields},
$\xi=\eta/\bar\eta$ is a root of unity, and $\eta^2=\xi\eta\bar\eta=\xi\varepsilon$.
 Let $\mu_L$ be the group of roots of
unity in $L$. If $\xi=\zeta^2$ with $\zeta\in\mu_L$, then $(\eta/\zeta)^2=\varepsilon$,
which is impossible, as $K(\sqrt\varepsilon)$ is totally real and $L$ is totally
imaginary. So $\xi$ is not a square in $\mu_L$. The cases $\mu_L=\mu_8,\mu_{10}$ occur only for $m=2,5$, where $u=1$. 
If $\mu_L=\{\pm1\}$ or $\mu_L=\mu_6$, then $-1$ is not a square in $\mu_L$, so
$\xi=-\zeta^2$ with $\zeta\in\mu_L$. Hence $(\eta/\zeta)^2=-\varepsilon$ and
$L=K(\sqrt{-\varepsilon})$. If $\mu_L=\mu_4$ or $\mu_L=\mu_{12}$, then $i$ is not a
square in $\mu_L$, so $\xi=i\zeta^2$ with $\zeta\in\mu_L$. Hence
$(\eta/\zeta)^2=i\varepsilon=\frac{(1+i)^2}{2}\varepsilon$, so $2\varepsilon\in L^{*2}$.
As $K(\sqrt{2\varepsilon})$ is totally real, we get $2\varepsilon\in K^{*2}$, and
$L=K(\sqrt{-1})$.
\end{proof}

For instance, for $K=\QQ(\sqrt3)$ we have $2\varepsilon=(1+\sqrt3)^2$, and the unit
$\eta=(1+\sqrt3)/(1+i)$ of $L=K(\sqrt{-1})=\QQ(\zeta_{12})$ has norm
$\eta\bar\eta=2+\sqrt3=\varepsilon$, so $\iota(\mathfrak o_L)=2$. On the other hand,
$\iota(\mathfrak o[i])=1$, since $\mathfrak o[i]^*/\mathfrak o^*$ is generated by $i$. This 
shows that the condition on $L$ in (2) is not sufficient.

Let $b$ be the number of $\Gamma^+$-orbits of elliptic points with
$\Gamma^+_z\not\subset\Gamma$. By Lemma~\ref{lem:ramified} and
Proposition~\ref{prop:orbits} (note that $\iota(O)=2$ implies $w(O)$ even, hence $w(O)\ge 2>1$),
\begin{equation}\label{eq:b}
 b=\sum_{\iota(O)=2}\ell(O)=\frac1{h_K}\sum_{\iota(O)=2}h(O)E(O).
\end{equation}

\begin{prop}\label{prop:comparison}
$\chi(Y)=2\chi(Y^+)-b/4$. In particular, if $\chi(Y^+)=1$ then $b\in\{0,4\}$ and
$\chi(Y)=1$ iff $b=4$.
\end{prop}

\begin{proof}
Since $\Gamma$ is normal of index $2$ in $\Gamma^+$, an element $\sigma\in\Gamma^+\setminus\Gamma$
induces an involution $\bar\sigma$ of $X$ with $X/\bar\sigma=X^+$. By
Lemma~\ref{lem:ramified}, $X\to X^+$ is a double cover branched exactly at the images of the
$b$ orbits with $\iota(O)=2$. Removing the $b$ branch points and their $b$ preimages,
$X\to X^+$ becomes an unramified double cover, so $e(X)-b=2\bigl(e(X^+)-b\bigr)$, i.e.\
$e(X)=2e(X^+)-b$. Theorem~\ref{thm:vigneras} applied to $\Gamma$ and $\Gamma^+$ gives
$4\chi(Y)=2\cdot4\chi(Y^+)-b$. If $\chi(Y^+)=1$, then $\chi(Y)=2-b/4$ is an integer $\ge1$
(Lemma~\ref{lem:q0}), so $b\in\{0,4\}$.
\end{proof}

\section{Proof of Theorem A}\label{sec:computation}

For each candidate $(K,\DQ)$ the quantities of
Sections~\ref{sec:setup}--\ref{sec:plus} are computed as follows.
\begin{enumerate}
\item \emph{CM fields.} By Lemma~\ref{lem:fields} only $L=K(\sqrt{-1})$, $K(\sqrt{-3})$,
  $K(\sqrt{-\varepsilon})$ (if $u=2$) and $K(\zeta_5)=\QQ(\zeta_5)$ (if $m=5$) contain orders with $w(O)>1$.
\item \emph{Orders with extra units.} For each such $L$ we enumerate representatives $v$
  of $\oO_L^*/\oO^*$. For $v\notin\oO^*$ the conductor $\mathfrak f_v$ of $\oO[v]$ is given
  by $\mathfrak f_v^2\,\mathfrak d_{L/K}=((v-\bar v)^2)$, $\mathfrak{d}_{L/K}$ denoting the relative discriminant.
  An order
  $O_{\mathfrak f}=\oO+\mathfrak f\oO_L$ contains $v$ iff $\mathfrak f\mid\mathfrak f_v$.
  Hence the orders with $w(O)>1$ are the $O_{\mathfrak f}$ with $\mathfrak f$ dividing some
  $\mathfrak f_v$, and $O_{\mathfrak f}^*/\oO^*=\{v:\mathfrak f\mid\mathfrak f_v\}$. This
  gives $w(O)$, $[\oO_L^*:O^*]$ and $\iota(O)$ (whether some $N_{L/K}(v)$ is not a square).
\item \emph{Numbers of orbits.} $h(O)$ and $E(O)$ are computed from $h_L$ and Artin symbols
  $(L/\pP)$ (Proposition~\ref{prop:orbits}), and give $\ell(O)$, $\chi(Y^+)$ by
  \eqref{eq:chi-ell}, $b$ by \eqref{eq:b} and $\chi(Y)$ by Proposition~\ref{prop:comparison}.
\item \emph{Types.} The type $(w;1,q)$ of the orbits of $O$ is computed from a generator
  $v$ of $O^*/\oO^*$ by Lemma~\ref{lem:rotation}, evaluating $\bar v/v$ at a complex
  place above each real place of $K$. The types of $\Gamma$ follow from
  Lemma~\ref{lem:ramified}.
\end{enumerate}
The computations were done in SageMath \cite{Sage}, using its PARI library \cite{PARI} for
class groups, units and the splitting of primes. All class groups and unit groups used were
certified with PARI's \texttt{bnfcertify}, so that the results do not depend on the generalized
Riemann hypothesis. The certification with \texttt{bnfcertify} was done with PARI/GP
2.19.1 and independently in SageMath 10.9 (with PARI 2.17.1). We provide
the SageMath package
\texttt{qshimura} \cite{qshimura}, which computes for arbitrary $(K,\DQ)$ and both groups
the volume, the elliptic points and their types, $\chi$, $H(\DQ)$, $b$, $e$ and $K^2$ of
the minimal resolution, $\dim S_{2r}$ and the bounds for $P_r$ of Section~\ref{sec:P2},
and which reproduces all tables of this paper. The results are listed in
Table~\ref{tab:candidates}.

\begin{proof}[Proof of Theorem A]
By Corollary~\ref{cor:candidates} only the pairs of Table~\ref{tab:candidates} can give
$\chi=1$. The table gives $\chi(Y^+)$ by \eqref{eq:chi-ell},
and $\chi(Y)$ by Proposition~\ref{prop:comparison}. The torsion free cases are those whose
volume term equals $\chi=1$. For $(3,\pP_2\pP_{13})$ and $\Gamma$ all four elliptic orbits
of $\Gamma^+$ have $\iota=2$ and stabilizer $\ZZ/2\ZZ$, so $\Gamma$ is torsion free.
\end{proof}

\begin{remark}[The surfaces of Theorem~A]\label{rem:biholo}
For all $16$ pairs $(K,\DQ)$ of Theorem~A we have $h_K=1$, hence $t(Q)=1$, and one checks
that the normalizer of $\OO$ contains an element of mixed-sign reduced norm.
By Remark~\ref{rem:type}, $X_\Lambda$ therefore depends, up to biholomorphism, only
on $(K,\DQ)$ up to conjugation and on $\Lambda$, and different such data give
non-biholomorphic surfaces. Thus the $25$ cases of Theorem~A give $19$ pairwise
non-biholomorphic surfaces $X_\Lambda$. In the six cases with $u=1$ we have $\Gamma=\Gamma^+$.
No $\DQ$ in Theorem~A is divisible by primes above two distinct split rational primes, so each
pair $(K,\DQ)$ up to conjugation gives exactly one surface for each $\Lambda$.
\end{remark}

\begin{remark}\label{rem:checks}
As an independent check we use a theorem of Vign\'eras
\cite[Introduction, Remarque~3]{Vigneras76}: $h_K^+\mid H(\DQ)$ and
$\chi(Y^+)=H(\DQ)/h_K^+$, where $H(\DQ)$ is the number of left ideal classes of a maximal
order in the totally definite quaternion algebra over $K$ ramified exactly at the primes
dividing $\DQ$ and the two infinite places. Under this identification the volume term of
\eqref{eq:chi-ell} is the Eichler mass $\frac12\zeta_K(-1)h_K\Phi(\DQ)$ divided by $h_K^+$,
and an order $O$ with $w(O)>1$ contributes $\frac{w(O)-1}{2w(O)}h(O)E(O)$ to $H(\DQ)$
\cite[(24)]{VignerasEnseign}, i.e.\ $\ell(O)$ orbits with local contribution
$\frac{w(O)-1}{4w(O)}$ each. We computed $H(\DQ)$ with an independent SageMath
implementation of the formulas of \cite[Th\'eor\`emes~3.1, 3.2]{VignerasEnseign} for
$m=2,3,5$ and for all squarefree $6\le m<200$, and all $\DQ$ with prime factors above primes $<50$\footnote{In
\cite[(42)]{VignerasEnseign} the contribution of the orders of $k_3=K(\sqrt{-3})$ with
conductor $\mathfrak f\mid2$, $\mathfrak f\ne1$, is written as $c\,E(2)$ with $c$ given by
\cite[(43)]{VignerasEnseign}. This presupposes that $E(\mathfrak f)$ is the same for all these
$\mathfrak f$. If $m\equiv1\bmod8$, so that $2\oO=\pP_2\pP_2'$, and $\DQ$ is divisible by exactly
one of $\pP_2,\pP_2'$, this is not the case, and $15\,E(2)$ has to be replaced by
$3E(\pP_2)+3E(\pP_2')+9E(2\oO)$, in analogy with \cite[(44)]{VignerasEnseign}. This affects
\cite[Th\'eor\`eme~3.1]{VignerasEnseign} for $m=33$ and $m=57$. For instance, for $m=33$ and
$\DQ=\pP_2\pP_{11}$ one gets $H=10$, whereas (42) gives $9$, which is not divisible by
$h_K^+=2$.}. It agrees with \eqref{eq:chi-ell} in all cases. The values of $H$ for the
cases of Theorem~A are listed in Table~\ref{tab:chi1}, and the cases with $H=1$ agree with
\cite[Table~8.2]{KirschmerVoight}. Our results also agree with the known instances in the literature: the six fake quadrics
of Theorem~A already appear in \cite{Shavel} and
\cite[Theorems~3.17--3.19]{FakeQuadrics}, the numbers of elliptic points for $\Gamma$
agree with the tables in \cite[Tabelle~3.2]{Schneider2}, as far as these cover our
candidates, and for $m=13$, $\DQ=\pP_3\pP_3'$ we obtain the invariants $\chi=2$ and
$K^2=2$ computed in \cite{Granath}.
\end{remark}

\section{The second plurigenus}\label{sec:P2}

For an irreducible co-compact $\Lambda\subset\PSl_2(\RR)^2$ and $r\geq1$ let
$S_{2r}(\Lambda)$ be the space of automorphic forms of weight $(2r,2r)$ for $\Lambda$,
i.e.\ of holomorphic functions $f$ on $\HH^2$ with
\[
  f(\lambda z)=(c_1z_1+d_1)^{2r}(c_2z_2+d_2)^{2r}f(z)\qquad\text{for all }\lambda\in\Lambda.
\]
Then $f\mapsto f\,(dz_1\wedge dz_2)^{\otimes r}$ identifies $S_{2r}(\Lambda)$ with the
$\Lambda$-invariant $r$-canonical forms on $\HH^2$.
\begin{thm}[Shimizu \cite{MR145106}, in the form of {\cite[(23)]{Vigneras76}}; see also {\cite[II, Theorem~3.5]{Freitag90}}]
\label{thm:dimension}
For $r\ge2$,
\[
  \dim S_{2r}(\Lambda)=\frac{(2r-1)^2}{4}\vol(\Lambda)+\sum_p e_r(p),\qquad
  e_r(p)=\frac1w\sum_{j=1}^{w-1}\frac{\zeta^{rj(1+q)}}{(1-\zeta^j)(1-\zeta^{qj})},
\]
$p$ running over the orbits of elliptic points, of type $(w;1,q)$, $\zeta=e^{2\pi i/w}$.
\end{thm}

The local term $e_r(p)$ depends only on the type of $p$. Replacing all $\alpha_j$ by
$\bar\alpha_j$ (i.e.\ $\lambda$ by $\lambda^{-1}$) does not change it.

\begin{lemma}\label{lem:plurigenera}
Let $\Lambda\subset\PSl_2(\RR)^2$ be an irreducible co-compact lattice and
$\pi:Y_\Lambda\to X_\Lambda$ the minimal resolution. Then for $r\ge2$
\[
  \chi(\OO_{Y_\Lambda})+\binom r2K_{Y_\Lambda}^2\ \le\ P_r(Y_\Lambda)\ \le\ \dim S_{2r}(\Lambda).
\]
In particular, $Y_\Lambda$ is of general type if $K_{Y_\Lambda}^2>0$, and
$\kappa(Y_\Lambda)\ge0$ if $K_{Y_\Lambda}^2=0$.
\end{lemma}

\begin{proof}
As in the proof of Lemma~\ref{lem:q0}, the restriction of a section of $rK_{Y_\Lambda}$ to the
complement of the exceptional curves pulls back to a $\Lambda$-invariant $r$-canonical
form $f\,(dz_1\wedge dz_2)^{\otimes r}$ outside the elliptic points, and $f$ extends
holomorphically to $\HH^2$ by Hartogs' theorem. This gives an injection
$H^0(Y_\Lambda,rK_{Y_\Lambda})\hookrightarrow S_{2r}(\Lambda)$, hence the upper bound.
For the lower bound we use that the canonical
divisor $K_X$ of $X=X_\Lambda$ is an ample $\QQ$-Cartier divisor with $K_X^2=2\vol(\Lambda)>0$.
Over each singular point $p$ of $X$ we write $K_{Y_\Lambda}=\pi^*K_X+Z_p$ near $\pi^{-1}(p)$,
where $Z_p=\sum_ia_iE_i$ is supported on the exceptional curves $E_i$ over $p$. The
coefficients $a_i\in\QQ$ are determined by the adjunction formula
$K_{Y_\Lambda}\cdot E_i=-2-E_i^2$.
Since $K_{Y_\Lambda}=\pi^*K_X+\sum_pZ_p$ and $\pi^*K_X\cdot E=0$ for every exceptional curve
$E$, we have
$\pi^*K_X\cdot K_{Y_\Lambda}=K_X^2>0$. If $D\in|-mK_{Y_\Lambda}|$ for some $m\ge1$, then
$0\le\pi^*K_X\cdot D=-mK_X^2<0$, as $\pi^*K_X$ is nef, $K_X$ being ample; a contradiction. Hence
$h^2(rK_{Y_\Lambda})=h^0((1-r)K_{Y_\Lambda})=0$ for $r\ge2$, and the Riemann--Roch theorem
gives $P_r(Y_\Lambda)\ge\chi(rK_{Y_\Lambda})=\chi(\OO_{Y_\Lambda})+\binom r2K_{Y_\Lambda}^2$.
If $K_{Y_\Lambda}^2>0$, then $P_r(Y_\Lambda)$ grows quadratically in $r$, so $Y_\Lambda$
is of general type. If $K_{Y_\Lambda}^2=0$, then
$P_r(Y_\Lambda)\geq\chi(\mathcal O_{Y_\Lambda})\geq1$ by Lemma~3.3, so
$\kappa(Y_\Lambda)\geq0$.
\end{proof}

\begin{remark}\label{rem:localRR}
Let $p$ be an elliptic point of type $(w;1,q)$ and $w/q=[b_1,\dots,b_s]$ the
Hirzebruch--Jung continued fraction. The exceptional curves of the minimal resolution over
$p$ form a chain of $s=s_p$ smooth rational curves with self-intersections $-b_i$, so
$e(Y_\Lambda)=e(X_\Lambda)+\sum_ps_p$. Noether's formula
$12\chi(Y_\Lambda)=K^2_{Y_\Lambda}+e(Y_\Lambda)$ and $e(X_\Lambda)=4\chi(Y_\Lambda)$
(Theorem~\ref{thm:vigneras}) give
\begin{equation}\label{eq:K2}
  K^2_{Y_\Lambda}=8\chi(Y_\Lambda)-\sum_ps_p
  =2\vol(\Lambda)+\sum_p\Bigl(2\,\frac{w_p-1}{w_p}-s_p\Bigr),
\end{equation}
the second equality by \eqref{eq:chi-e}, $w_p$ being the order of the stabilizer of $p$.
The numbers $s_p$ and the local terms $e_2(p)$ of Theorem~\ref{thm:dimension} are listed in Table~\ref{tab:local} for
all types that occur in Theorem~A.
\end{remark}

\begin{table}[htbp]
\centering\small
\begin{tabular}{lccl}
type & $e_2(p)$ & $s_p$ & $[b_1,\dots,b_s]$\\\hline
$(2;1,1)$ & $1/8$ & $1$ & $[2]$\\
$(3;1,1)$ & $-2/9$ & $1$ & $[3]$\\
$(3;1,2)$ & $2/9$ & $2$ & $[2,2]$\\
$(4;1,1)$ & $1/16$ & $1$ & $[4]$\\
$(4;1,3)$ & $5/16$ & $3$ & $[2,2,2]$\\
$(5;1,2)$, $(5;1,3)$ & $-1/5$ & $2$ & $[3,2]$, $[2,3]$\\
$(6;1,1)$ & $19/72$ & $1$ & $[6]$\\
$(6;1,5)$ & $35/72$ & $5$ & $[2,2,2,2,2]$\\
$(12;1,5)$ & $35/144$ & $3$ & $[3,2,3]$\\
$(12;1,7)$ & $-17/144$ & $3$ & $[2,4,2]$
\end{tabular}
\caption{Local invariants of the singularities occurring in Theorem~A: the local term
$e_2(p)$ of $\dim S_4$, the number $s_p$ of exceptional curves, and the Hirzebruch--Jung
continued fraction.}
\label{tab:local}
\end{table}

\begin{table}[htbp]
\centering\footnotesize
\setlength{\tabcolsep}{3pt}
\begin{tabular}{lrlclrrrrrcl}
group & $m$ & $\DQ$ & $\vol$ & elliptic points & $e(Y_\Lambda)$ & $K^2$ & $H$ & $b$ & $\dim S_4$ & $P_2$ & $\kappa$\\\hline
$\Gamma=\Gamma^+$ & 2 & $\pP_{2}(3)$ & $4/3$ & $2\times(3;1,1)$, $2\times(3;1,2)$ & 10 & 2 & 1 & --- & 3 & 3 & 2\\
$\Gamma=\Gamma^+$ & 2 & $\pP_{2}(5)$ & $4$ & --- & 4 & 8 & 1 & --- & 9 & 9 & 2\\
$\Gamma=\Gamma^+$ & 2 & $\pP_{2}\pP_{7}$ & $1$ & $2\times(4;1,1)$, $2\times(4;1,3)$ & 12 & 0 & 1 & --- & 3 & 1--3 & 1 or 2\\
$\Gamma^+$ & 3 & $\pP_{2}\pP_{3}$ & $1/3$ & $2\times(12;1,5)$, $2\times(12;1,7)$ & 16 & $-4$ & 2 & 4 & 1 & 0--1 & $\le1^{(\ast)}$\\
$\Gamma^+$ & 3 & $\pP_{2}(5)$ & $4$ & --- & 4 & 8 & 2 & 0 & 9 & 9 & 2\\
$\Gamma^+$ & 3 & $\pP_{2}\pP_{13}$ & $2$ & $4\times(2;1,1)$ & 8 & 4 & 2 & 4 & 5 & 5 & 2\\
$\Gamma^+$ & 3 & $\pP_{3}\pP_{13}$ & $4$ & --- & 4 & 8 & 2 & 0 & 9 & 9 & 2\\
$\Gamma$ & 3 & $\pP_{2}\pP_{3}$ & $2/3$ & $2\times(6;1,1)$, $2\times(6;1,5)$ & 16 & $-4$ & --- & --- & 3 & 0--3 & $?^{(\ast)}$\\
$\Gamma$ & 3 & $\pP_{2}\pP_{13}$ & $4$ & --- & 4 & 8 & --- & --- & 9 & 9 & 2\\
$\Gamma=\Gamma^+$ & 5 & $(2)\pP_{5}$ & $4/5$ & $2\times(5;1,2)$, $2\times(5;1,3)$ & 12 & 0 & 1 & --- & 1 & 1 & 1\\
$\Gamma=\Gamma^+$ & 5 & $(2)\pP_{11}$ & $2$ & $4\times(2;1,1)$ & 8 & 4 & 1 & --- & 5 & 5 & 2\\
$\Gamma^+$ & 6 & $\pP_{2}\pP_{3}$ & $1$ & $2\times(4;1,1)$, $2\times(4;1,3)$ & 12 & 0 & 2 & 4 & 3 & 1--3 & 1 or 2\\
$\Gamma^+$ & 6 & $\pP_{3}\pP_{5}$ & $4$ & --- & 4 & 8 & 2 & 0 & 9 & 9 & 2\\
$\Gamma$ & 6 & $\pP_{2}\pP_{3}$ & $2$ & $4\times(2;1,1)$ & 8 & 4 & --- & --- & 5 & 5 & 2\\
$\Gamma^+$ & 7 & $\pP_{2}\pP_{3}$ & $4/3$ & $2\times(3;1,1)$, $2\times(3;1,2)$ & 10 & 2 & 2 & 0 & 3 & 3 & 2\\
$\Gamma=\Gamma^+$ & 13 & $(2)\pP_{3}$ & $2$ & $4\times(2;1,1)$ & 8 & 4 & 1 & --- & 5 & 5 & 2\\
$\Gamma^+$ & 21 & $(2)\pP_{3}$ & $2$ & $4\times(2;1,1)$ & 8 & 4 & 2 & 0 & 5 & 5 & 2\\
$\Gamma^+$ & 21 & $(2)\pP_{5}$ & $4$ & --- & 4 & 8 & 2 & 0 & 9 & 9 & 2\\
$\Gamma^+$ & 33 & $\pP_{2}\pP_{3}$ & $2$ & $4\times(2;1,1)$ & 8 & 4 & 2 & 0 & 5 & 5 & 2\\
\end{tabular}
\caption{Invariants of the $25$ cases ($19$ different quotients, Remark~\ref{rem:biholo}) $Y_\Lambda$ with $\chi(Y_\Lambda)=1$ (one discriminant of each
conjugate pair, and $\Gamma=\Gamma^+$ iff $u=1$). In all cases $e(X_\Lambda)=4$
and $q=p_g=0$. The elliptic points are given by their numbers and types, $e(Y_\Lambda)$ and $K^2$
refer to the minimal resolution, $H=H(\DQ)$ is the class number of Remark~\ref{rem:checks}
(for $\Gamma^+$), $b$ the number of Proposition~\ref{prop:comparison} (for $u=2$), and the range
for $P_2$ is $\max(0,1+K^2)\le P_2\le\dim S_4$ (Lemma~\ref{lem:plurigenera}). $(^\ast)$ Numerical computations indicate $P_2=0$, i.e.\ $\kappa=-\infty$ (Remark~\ref{rem:rational}).}
\label{tab:chi1}
\end{table}

\begin{proof}[Proof of Theorem B]
We use the data of Table~\ref{tab:chi1} which are obtained as follows. The elliptic points of $\Gamma^+$ and their types are
given by Proposition~\ref{prop:orbits} and Lemma~\ref{lem:rotation} (Section~\ref{sec:computation},
step~4), those of $\Gamma$ by Lemma~\ref{lem:ramified}. Then $K_{Y_\Lambda}^2$ follows from
Remark~\ref{rem:localRR} and $\dim S_4$ from Theorem~\ref{thm:dimension}, using
Table~\ref{tab:local}. For example, for $\Gamma^+$ and $(3,\pP_2\pP_3)$ we have
$\vol=\frac13$ and two points of each of the types $(12;1,5)$ and $(12;1,7)$, so
$\dim S_4=\frac94\cdot\frac13+2\cdot\frac{35}{144}-2\cdot\frac{17}{144}=1$ and
$K_{Y^+}^2=8-4\cdot3=-4$ by \eqref{eq:K2}.

\emph{(1) and (2).} For all surfaces of Table~\ref{tab:chi1} except $(3,\pP_2\pP_3)$ we have
$K_{Y_\Lambda}^2\ge0$, hence $P_2(Y_\Lambda)\ge1+K_{Y_\Lambda}^2\ge1$ by
Lemma~\ref{lem:plurigenera}, so $Y_\Lambda$ is not rational. If $K_{Y_\Lambda}^2>0$, then
$Y_\Lambda$ is of general type by Lemma~\ref{lem:plurigenera}. This leaves the cases listed
in (2). 
For a minimal surface of general type the canonical divisor $K$ is nef and $K^2\geq1$, so
$h^2(2K)=h^0(-K)=0$.
The Riemann--Roch theorem gives
$P_2\geq \chi(2K)=\chi+K^2\geq\chi+1$. 
For $p_g=q=0$ this means
$P_2\geq2$. Hence $P_2\leq1$ excludes general type, as $P_2$ is a birational invariant.
For $(5,(2)\pP_5)$ we have $P_2=\dim S_4=1$, so $\kappa\in\{0,1\}$.

\emph{(3).} For $\Gamma^+$ and $(3,\pP_2\pP_3)$ we have $P_2\le\dim S_4=1$, so $Y^+$ is not of
general type. If it is not rational, then $P_2(Y^+)\ge1$ by Castelnuovo's criterion, since
$q(Y^+)=0$ (Lemma~\ref{lem:q0}). Hence $\kappa(Y^+)\in\{0,1\}$. By classification of surfaces the minimal model
$Y^+_{\min}$ has $K^2_{Y^+_{\min}}=0$, and $Y^+$ is obtained from $Y^+_{\min}$ by
$K^2_{Y^+_{\min}}-K^2_{Y^+}=4$ blow-ups.
\end{proof}
Numerical computations indicate that $Y^+$ and $Y$ for $(3,\pP_2\pP_3)$ are rational (see Remark~\ref{rem:rational}).
\section{The bound $K^2>0$ and the proof of Theorem C}\label{sec:K2}

By Lemma~\ref{lem:plurigenera}, $Y_\Lambda$ is of general type if $K^2_{Y_\Lambda}>0$. We show
that this holds outside an explicit finite set of pairs $(K,\DQ)$, and then compute
$K^2_{Y_\Lambda}$ exactly for these pairs.

\subsection*{A local inequality}
Write $\chi(Y_\Lambda)=\frac14\vol(\Lambda)+E_\Lambda$, where by \eqref{eq:chi-e}
\[
  E_\Lambda=\frac14\sum_{w\ge2}a_w(\Lambda)\frac{w-1}w
\]
is the contribution of the elliptic points. By \eqref{eq:K2},
$K^2_{Y_\Lambda}=2\vol(\Lambda)+8E_\Lambda-\sum_ps_p$: an orbit of type $(w;1,q)$
contributes $\frac{w-1}{4w}$ to $E_\Lambda$ and the number $s_p$ of its exceptional curves
to $\sum_ps_p$. To compare $\sum_p s_p$ with the term $8E_\Lambda$, we show:

\begin{lemma}\label{lem:local-ineq}
$\sum_ps_p\le(8+\rho)\,E_\Lambda$, with $\rho=\frac{32}5$ if $D_K\notin\{5,8,12\}$ and
$\rho=\frac{200}{11}$ in general. Consequently
$K^2_{Y_\Lambda}\ge2\vol(\Lambda)-\rho\,E_\Lambda$.
\end{lemma}

\begin{proof}
Since $s_p$ depends only on the type of $p$, we write $s_{(w;1,q)}$ for $s_p$
if $p$ is of type $(w;1,q)$. Since the types $(w;1,q)$ and $(w;1,-q)$ occur equally often (Proposition~\ref{prop:orbits}),
it suffices to show
\[
  \tfrac12\bigl(s_{(w;1,q)}+s_{(w;1,-q)}\bigr)\le(8+\rho)\,\frac{w-1}{4w}
\]
for all types that occur. Let $\gamma\in \Lambda$ be a generator of the stabilizer group of an elliptic
point of type $(w;1,q)$. Then $L=K(\gamma)$ is a CM extension of $K$ and $\zeta_w=\bar\gamma/\gamma\in L$ is 
a primitive $w$-th root of unity in $L$. By the proof of Lemma~\ref{lem:fields} $w\le12$. For
$q\equiv\pm1\bmod w$ the two chains are $[w]$ and $[2,\dots,2]$, with $1$ and $w-1$ curves, so
the left hand side is $\frac w2$, and the inequality holds with
$8+\rho=\frac{2w^2}{w-1}$, i.e.\ $\rho=\frac{2(w-2)^2}{w-1}$, which is increasing in $w$. A
direct computation shows that the types $(w;1,\pm q)$ with $w\le12$ and $q\not\equiv\pm1\bmod w$
give smaller values. 
%
%
Hence the bound $\rho=\frac{200}{11}$ ($w=12$). If $D_K\notin\{5,8,12\}$, then
$L\notin\{\QQ(\zeta_5),\QQ(\zeta_8),\QQ(\zeta_{12})\}$, so $\QQ(\zeta_w)$ is $\QQ$ or imaginary
quadratic and $w\in\{2,3,4,6\}$. For these $w$ every $q$ prime to $w$ satisfies
$q\equiv\pm1\bmod w$, and we get $\rho=\frac{32}{5}$ ($w=6$).
For $\Gamma$ the types $(w/2;1,q)$ of Lemma~\ref{lem:ramified} are of the same kind.
\end{proof}

\subsection*{A criterion for $K_{Y_{\Lambda}}^2>0$}
Put $S(\DQ)=\frac1{h_K}\sum_Oh(O)E(O)\frac{w(O)-1}{w(O)}$, the sum over the orders $O$ with
$w(O)>1$ in the fields of Lemma~\ref{lem:fields}. By \eqref{eq:chi-ell} and
Proposition~\ref{prop:orbits}, $E_{\Gamma^+}=S(\DQ)/(2u)$, and $\vol(\Gamma^+)=\frac2u\zeta_K(-1)\Phi(\DQ)$. If $u=2$, then
$\vol(\Gamma)=2\vol(\Gamma^+)$ and $E_\Gamma=2E_{\Gamma^+}-\frac b4\le2E_{\Gamma^+}$ by
Proposition~\ref{prop:comparison}. Hence Lemma~\ref{lem:local-ineq} gives, for both groups,
\begin{equation}\label{eq:K2crit}
  K^2_{Y_\Lambda}>0\qquad\text{if}\qquad S(\DQ)<\tfrac8\rho\,\zeta_K(-1)\,\Phi(\DQ).
\end{equation}
To bound $S(\DQ)$ we use $E(O)\le2^{\omega(\DQ)}$, with $\omega(\DQ)$ the number of prime factors
of $\DQ$, and the following facts.
\begin{enumerate}
\item \emph{Conductors.} If $v\in O^*\setminus\oO^*$, then $\xi=v/\bar v\ne1$ is a root of
  unity, and the conductor $\mathfrak{f}$ of $\mathfrak{o}[v]$ satisfies
$\mathfrak{f}^2 \mathfrak{d}_{L/K} = ((v-\bar v)^2) = ((\xi-1)^2)$ as ideals of
$\mathfrak{o}_L$ (see Section~\ref{sec:computation}, step (2)), since $v-\bar v=\bar v(\xi-1)$.
  Hence the conductor of $O$ divides $(2)$, $(3)$ or $(5)$, according to whether $\xi$ has order
  a power of $2$, $3$ or $5$ (otherwise $\xi-1$ is a unit), and by \eqref{eq:hO}
  $h(O)\le h_LN(\mathfrak f)\prod_{\pP\mid\mathfrak f}(1+N(\pP)^{-1})$, as
  $[\oO_L^*:O^*]\ge1$ and $(L/\pP)\ge-1$.
\item \emph{Class numbers.} Each field $L\ne\QQ(\zeta_5)$ of Lemma~\ref{lem:fields} is a
  biquadratic extension of $\QQ$ with real quadratic subfield $K$ and imaginary quadratic
  subfields $k_1,k_2$, of discriminants $d_1,d_2$. Since $L$ is an abelian CM field
  with maximal real subfield $K$, \cite[Theorem~4.17]{Washington} gives
  $h_L/h_K=Q_Lw_L\prod_{\chi\text{ odd}}(-\frac12B_{1,\chi})$, where $Q_L=[\oO_L^*:\mu_L\oO^*]$
  is Hasse's unit index, $w_L=\#\mu_L$ is the number of roots of unity in $L$, $\chi$ runs over
  all odd Dirichlet characters associated with $L$, and $B_{1,\chi}$ are the generalized Bernoulli numbers. The odd
  characters are $\chi_{d_1},\chi_{d_2}$, and the same theorem for $k_i$ gives
  $h(d_i)=w_i(-\frac12B_{1,\chi_{d_i}})$, $w_i$ being the number of roots of unity in $k_i$ (note that $Q_{k_i}=1$, since all units of an imaginary quadratic field are roots of unity). Hence
  $h_L/h_K=\frac{Q_Lw_L}{w_1w_2}h(d_1)h(d_2)$. Here $Q_L\in\{1,2\}$
  \cite[Theorem~4.12]{Washington}, and $Q_Lw_L\le w_1w_2$ in all cases. Namely, $w_L=w_1w_2/2$ 
%
%
%
  except
  for $L=\QQ(\zeta_8)$, where $w_L=w_1w_2=8$ and $Q_L=1$ \cite[Corollary~4.13]{Washington}. So $h_L/h_K\le h(d_1)h(d_2)$. For $K(\sqrt{-1})$,
  $K(\sqrt{-3})$ and $K(\sqrt{-\varepsilon})$ one of the $d_i$ is $-4$, $-3$, resp.\ the
  discriminant of $\QQ(\sqrt{-c})$, where $c$ is the squarefree part of
  $\mathrm{Tr}(\varepsilon)+2$.  Moreover $|d_1d_2|=D_KN(\mathfrak{d}_{L/K})\le 16D_K$. The equality follows from
$|d_L|=D_K^2N(\mathfrak{d}_{L/K})$ and the conductor-discriminant formula
$|d_L|=D_K|d_1d_2|$ \cite[Theorem 3.11]{Washington}. Here $N(\mathfrak{d}_{L/K})\le 16$, since $\mathfrak{d}_{L/K}$ divides
$((v-\bar v)^2)$ for every $v\in\oO_L\setminus\oO$ (Section~\ref{sec:computation}, step (2)), and
$(v-\bar v)^2=-4,\,-4\varepsilon,\,-3$ for
$v=\sqrt{-1},\,\sqrt{-\varepsilon},\,\zeta_3$.
\item \emph{Unit groups.} $w(O)\le4$, $6$, $2$ for orders in $K(\sqrt{-1})$, $K(\sqrt{-3})$,
  $K(\sqrt{-\varepsilon})$ respectively, if $D_K\notin\{5,8,12\}$.
\end{enumerate}
For a rational prime $\ell$ let $A_\ell=\sum_{\mathfrak f\mid\ell\oO}N(\mathfrak f)
\prod_{\pP\mid\mathfrak f}(1+N(\pP)^{-1})$, i.e.\ $A_\ell=(\ell+2)^2$, $\ell^2+2$,
$\ell^2+2\ell+2$ if $\ell$ is split, inert, ramified in $K$. 
%
%
%
Then for $D_K\notin\{5,8,12\}$
\[
  \frac{S(\DQ)}{2^{\omega(\DQ)}}\ \le\ B_K:=\tfrac34A_2\,h(d_{-m})+\tfrac56(A_2+A_3)\,h(d_{-3m})
  +\tfrac12A_2\,h(d_{-c})h(d_{-cm}),
\]
where $d_{-n}$ is the discriminant of $\QQ(\sqrt{-n})$ and the last term only occurs if
$u=2$ and $K(\sqrt{-\varepsilon})$ differs from $K(\sqrt{-1})$ and $K(\sqrt{-3})$.
The coefficients $\frac34,\frac56,\frac12$ in $B_K$ are the bounds for
$\frac{w(O)-1}{w(O)}$ that follow from (3) for the orders in $K(\sqrt{-1})$,
$K(\sqrt{-3})$ and $K(\sqrt{-\varepsilon})$. For $D_K\in\{5,8,12\}$ larger
$w(O)\le12$ can occur, and we define $B_K$ by the same formula with the
coefficients $\frac{11}{12},\frac{11}{12},\frac9{10}$ instead. For $D_K=5$ we
add the term $\frac9{10}(A_2+A_5)$ for the orders of $\QQ(\zeta_5)$, which has
class number $1$. The conductors of these orders divide $(2)$ or $(5)$, and
$w(O)\le10$. Then $S(\DQ)\le2^{\omega(\DQ)}B_K$ holds for all $K$.
Let $\rho$ be as in Lemma~8.1, i.e. $\rho=\frac{200}{11}$ if
$D_K\in\{5,8,12\}$ and $\rho=\frac{32}5$ otherwise, and put
$T_K=B_K\big/\bigl(\frac8\rho\zeta_K(-1)\bigr)$. Since
$\Phi(\DQ)=2^{\omega(\DQ)}\prod_{\pP\mid\DQ}\frac{N(\pP)-1}2$,
\eqref{eq:K2crit} yields
\begin{equation}\label{eq:TK}
  K^2_{Y_\Lambda}>0\qquad\text{if}\qquad\prod_{\pP\mid\DQ}\frac{N(\pP)-1}2>T_K .
\end{equation}
The left hand side is at least $\frac14$, since at most two prime ideals of $K$
have norm $2$. Hence, if $T_K<\frac14$, then $K^2_{Y_\Lambda}>0$ for all $\DQ$.

\subsection*{An analytic bound}
We want to bound the class numbers in $B_K$ from above to show that
$T_K<\frac14$ for all sufficiently large $D_K$.
For an imaginary quadratic discriminant $d<-4$ we have $h(d)=\sqrt{|d|}L(1,\chi_d)/\pi$. The character $\chi_d$ is odd and
primitive modulo $|d|$, so Ramar\'e \cite[Corollary~1]{Ramare04} (odd case, with $h=k=1$) gives
$L(1,\chi_d)\le\frac12\log|d|+\theta+\frac{3\pi}{2|d|}$ with $\theta=\frac12(5-2\log6)$. The
resulting bound $h(d)\le\frac{\sqrt{|d|}}\pi\bigl(\frac12\log|d|+\theta+\frac{3\pi}{2|d|}\bigr)$
also holds for $d=-3,-4$. Suppose that $|d_1d_2|\le X$. 
Put $f_i = (1/2) \log|d_i| + \theta + 3 \pi/(2|d_i|) > 0$, so that
$h(d_i)\le \frac{\sqrt{|d_i|}}{\pi}f_i$. As $|d_i| \ge 3$, $3 \pi/(2|d_i|) \le \pi/2$, hence
$f_i \le (1/2) \log|d_i| + \theta + \pi/2$. By the arithmetic-geometric mean inequality
\begin{align*}
   f_1f_2 &\le \Bigl(\frac{f_1+f_2}{2}\Bigr)^2\\
          &\le \left(\frac{1}{4} \log|d_1 d_2| + \theta + \frac{\pi}{2} \right)^2. 
\end{align*}
 Therefore
 \begin{align*}
   h(d_1) h(d_2) &\le \frac{\sqrt{|d_1 d_2|}}{\pi^2} \left(\frac{1}{4} \log|d_1 d_2| + \theta + \frac{\pi}{2}\right)^2\\
                 &\le \frac{\sqrt X}{\pi^2}\bigl(\frac14\log X+\theta+\frac\pi2\bigr)^2,
\end{align*}
since $|d_1 d_2| \le X$.     
Both bounds are increasing in $|d|$ for $|d|\ge3$, resp.\ in $X$. Together with
$\zeta_K(-1)\ge D_K^{3/2}/360$ (proof of Proposition~\ref{prop:chi-large}) and the bounds
$|d_{-m}|\le4D_K$, $|d_{-3m}|\le12D_K$, $|d_{-c}d_{-cm}|\le16D_K$ for the discriminants
$d_{-n}$ in $B_K$ (which follow from $|d_1d_2|\le16D_K$ in (2) above), $A_2\le16$, $A_3\le25$, this
gives, for $D_K\notin\{5,8,12\}$,
\[
  T_K\le\frac{P(\log D_K)}{D_K}+\frac{C}{D_K^2},\qquad C=2592+2460\sqrt3,
\]
where, with $\nu=\log2+\theta+\frac\pi2$,
\begin{align*}
  P(t)&=\frac{576}{\pi^2}t^2+\Bigl(\frac{3456+9840\sqrt3}{\pi}+\frac{4608\,\nu}{\pi^2}\Bigr)t\\
  &\quad+\frac{6912(\log2+\theta)+19680\sqrt3\,(\frac12\log12+\theta)}{\pi}+\frac{9216\,\nu^2}{\pi^2};
\end{align*}
%
%
%
%
numerically $P(t)\approx58.36\,t^2+7912.8\,t+32497.5$. 
Since $P$ has positive coefficients and $(\log D)^k/D$ is decreasing for
$D\ge e^k$, the bound is decreasing in $D_K\ge13$, and it is smaller than
$1/4$ for $D_K\ge591910$.

\subsection*{The finite computation}
For each of the $179929$ fundamental discriminants $D_K<591910$ we first computed $T_K$ with
$\zeta_K(-1)$ from Siegel's formula and with every class number $h(d)$ replaced by Ramar\'e's
upper bound above. Except for $12815$ fields, all with $D_K\le139193$, this already shows that
no $\DQ$ violates \eqref{eq:TK}. For these $12815$ fields we computed $T_K$ with the exact class
numbers of the $24222$ imaginary quadratic fields involved, all certified with PARI's
\texttt{bnfcertify} \cite{PARI}. 
For $2010$ fields, all with $D_K\le19169$, there remain discriminants $\DQ$
violating \eqref{eq:TK}. Up to conjugation of $\DQ$, there are $19547$ such
pairs $(K,\DQ)$. For these we computed $K^2_{Y_\Lambda}$ exactly for both
groups ($27488$ triples $(K,\DQ,\Lambda)$, where $\Gamma=\Gamma^+$ is counted
once), as in Sections~\ref{sec:computation} and~\ref{sec:P2}. The class groups and unit groups of the
$7123$ number fields involved (the fields $K$ and their CM extensions of
Lemma~\ref{lem:fields}) were certified with \texttt{bnfcertify}, so that the computation does
not depend on the generalized Riemann hypothesis. Exactly $14$ of the surfaces have
$K^2_{Y_\Lambda}\le0$. They are listed in Table~\ref{tab:K2}.

\textbf{Kodaira dimensions.} The five surfaces of Table~\ref{tab:K2} with $\chi=1$ are those of
Theorem~B(2). The other nine have $p_g=\chi-1\ge1$ (Lemma~\ref{lem:q0}), hence $\kappa\ge0$. A
surface with $\kappa=0$ and $q=0$ is a blow up of a K3 surface or of an Enriques surface, so
it has $p_g\le1$ and $P_2=1$. If $\chi=3$, then $p_g=2$. If $\chi=2$ and $K^2_{Y_\Lambda}=0$,
then $P_2(Y_\Lambda)\ge\chi+K^2_{Y_\Lambda}=2$ by Lemma~\ref{lem:plurigenera}. Hence
$\kappa\ge1$ in these six cases. For a minimal surface $S$ of general type we have
$P_2(S)\ge\chi+K_S^2\ge\chi+1$ (see the proof of Theorem~B). For $(5,(2)(3))$ and
$(17,\pP_2\pP_2')$ we have $P_2\le\dim S_4=2=\chi$, so $\kappa(Y_\Lambda)=1$. 
Then the minimal model of $Y_\Lambda$ has $K^2=0$, and since $K^2_{Y_\Lambda}=0$, $Y_\Lambda$
is minimal. For $(5,(2)\pP_5)$ we have $\chi=1$, $K^2_{Y_\Lambda}=0$ and $\dim S_4=1$, so
$P_2=1$ by Lemma~\ref{lem:plurigenera}. Hence $\kappa\ge0$, and $Y_\Lambda$ is not of general
type since $P_2<\chi+1$. As before, $Y_\Lambda$ is minimal. If $\kappa=0$, then
$K_{Y_\Lambda}$ would be numerically trivial. But over each point of type $(5;1,2)$ the
surface $Y_\Lambda$ contains a $(-3)$-curve $E$, and $K_{Y_\Lambda}\cdot E=1$ by adjunction.
Hence $Y_\Lambda$ is a minimal properly elliptic surface. For $(2,\pP_2\pP_7)$ and for
$(6,\pP_2\pP_3)$ with $\Gamma^+$ we have $K^2_{Y_\Lambda}=0$, so $P_2\ge\chi+K^2_{Y_\Lambda}=1$
by Lemma~\ref{lem:plurigenera} and $\kappa\ge0$.
If $\kappa\le1$, then $Y_\Lambda$ is minimal as before, and $\kappa=0$ is excluded in the same
way by the $(-4)$-curves over the points of type $(4;1,1)$, where $K_{Y_\Lambda}\cdot E=2$.
Hence $\kappa\in\{1,2\}$ in these two cases. This proves Theorem~C.

\medskip

For all
pairs of Table~\ref{tab:K2} we have $h_K=1$, so $t(Q)=1$, and, as in Remark~\ref{rem:biholo},
one checks that the normalizer of $\OO$ contains an element of mixed-sign reduced norm.
Hence these are $14$ pairwise
non-biholomorphic quotients, independent of the choice of $\OO$. Again, no $\DQ$ in
Table~\ref{tab:K2} is divisible by primes above two distinct split rational primes. The
computation is contained in the notebook \texttt{K2\_bound.ipynb} of the package
\texttt{qshimura} \cite{qshimura}.

\begin{table}[htbp]
\centering\small
\begin{tabular}{llllrrl}
group & $m$ & $\DQ$ & $\chi$ & $K^2$ & $\dim S_4$ & $\kappa$\\\hline
$\Gamma=\Gamma^+$ & 2 & $\pP_2\pP_7$ & 1 & 0 & 3 & 1 or 2\\
$\Gamma^+$ & 3 & $\pP_2\pP_3$ & 1 & $-4$ & 1 & $\le1^{(\ast)}$\\
$\Gamma$ & 3 & $\pP_2\pP_3$ & 1 & $-4$ & 3 & $?^{(\ast)}$\\
$\Gamma=\Gamma^+$ & 5 & $(2)\pP_5$ & 1 & 0 & 1 & 1\\
$\Gamma^+$ & 6 & $\pP_2\pP_3$ & 1 & 0 & 3 & 1 or 2\\\hline
$\Gamma=\Gamma^+$ & 5 & $(2)(3)$ & 2 & 0 & 2 & 1\\
$\Gamma^+$ & 3 & $\pP_2\pP_{11}$ & 2 & $-2$ & 4 & $\ge0$\\
$\Gamma^+$ & 6 & $\pP_2\pP_5$ & 2 & $-2$ & 6 & $\ge0$\\
$\Gamma=\Gamma^+$ & 17 & $\pP_2\pP_2'$ & 2 & 0 & 2 & 1\\
$\Gamma^+$ & 21 & $\pP_3\pP_5$ & 2 & 0 & 8 & $\ge1$\\
$\Gamma^+$ & 33 & $\pP_2\pP_2'$ & 2 & $-4$ & 4 & $\ge0$\\
$\Gamma$ & 3 & $\pP_2\pP_{11}$ & 3 & 0 & 9 & $\ge1$\\
$\Gamma^+$ & 3 & $\pP_3\pP_{11}$ & 3 & 0 & 9 & $\ge1$\\
$\Gamma^+$ & 57 & $\pP_2\pP_2'$ & 3 & $-2$ & 7 & $\ge1$
\end{tabular}
\caption{The surfaces $Y_\Lambda$ with $K^2_{Y_\Lambda}\le0$ (one discriminant of each
conjugate pair, and $\Gamma=\Gamma^+$ iff $u=1$). $^{(\ast)}$Numerical computations indicate $\kappa=-\infty$ (Remark~\ref{rem:rational}).}
\label{tab:K2}
\end{table}

\section{Remarks and open questions}\label{sec:questions}
We close with remarks and open questions which we intend to discuss in forthcoming papers:

\begin{remark}\label{rem:rational}

In the case $(K,\DQ)=(\QQ(\sqrt3),\pP_2\pP_3)$, Theorem~B cannot decide whether the surfaces
$Y^+$ and $Y$ are rational. Numerical experiments indicate that both surfaces are rational.
The idea is as follows. Since $q=0$, by Castelnuovo's criterion it suffices to show $P_2=0$.
As $H^0(Y_{\Lambda},2K_{Y_{\Lambda}})$ embeds into $S_4(\Lambda)$, we need to show that no
non-zero cusp form of weight $(4,4)$ extends to a bicanonical form on $Y_{\Lambda}$. In local
coordinates $t=(t_1,t_2)$ centred at an elliptic point $p$, write
$f\,(dz_1\wedge dz_2)^{\otimes2}=g(t)\,(dt_1\wedge dt_2)^{\otimes2}$. Then, the extension condition is
linear in the Taylor coefficients of $g$. More precisely, for $\Gamma^+$ a form extends over the
chain above a point of type $(12;1,5)$ if and only if the constant term of $g$ vanishes, and over
the chain above a point of type $(12;1,7)$ if and only if the coefficient of $t_1t_2$ vanishes.
For $\Gamma$, the covering involution of $X\to X^+$ splits $S_4(\Gamma)=S_4(\Gamma^+)\oplus V^-$
with $\dim V^-=2$. One shows that only the points of type $(6;1,1)$ impose conditions, namely the 
three coefficients of degree $2$ must vanish, and these conditions split accordingly. After setting 
up the groups explicitly with Sage and PARI, we used a two-dimensional generalisation of a method of
Voight--Willis to compute the beginning of the Taylor expansions at the elliptic points by linear
algebra. The relevant coefficients turn out to be far from zero.

The same method applies to the other surfaces in Table~\ref{tab:K2} whose Kodaira dimension is not 
determined by Theorem~C. In each case
$P_2=\dim S_4(\Lambda)-r$, where $r$ is the rank of the linear conditions imposed by the
non-canonical elliptic points, and by the classification of surfaces the exact value of $P_2$
often determines the Kodaira dimension. For instance, for $(2,\pP_2\pP_7)$ and for
$(6,\pP_2\pP_3)$ with $\Gamma^+$, $P_2=1$ would give $\kappa=1$ (see the proof of Theorem~C).
Our computations rely on floating-point arithmetic without rigorous error bounds, but they
pass several consistency checks. We intend to present the details in a separate paper.

\end{remark}

\begin{question}
What are the Kodaira dimensions of $Y_\Lambda$ for $(\QQ(\sqrt2),\pP_2\pP_7)$ and for
$(\QQ(\sqrt6),\pP_2\pP_3)$ with $\Gamma^+$, where $\kappa\in\{1,2\}$, and of the seven surfaces with $\chi\ge2$ in Table~\ref{tab:K2} whose Kodaira dimension is not
determined by Theorem~C?
\end{question}

\begin{question}\ \ 

\begin{enumerate}
    \item One can ask more generally to classify the surfaces with $\chi=1$ for other groups in the commensurability class: for 
    instance Eichler orders of higher level, normalizers of orders (as in \cite{Granath, FakeQuadrics}), and
the groups $\Gamma$, $\Gamma^+$ for non-maximal orders.
    \item On the other hand, let $Q$ be indefinite but not totally indefinite over a totally real field $K$ of degree
$d$, split at $2$ infinite places. Then $\OO^{(1)}$ acts on $\HH^2$, and the methods of
this paper apply in principle (e.g.\ cubic fields with one
ramified infinite place). Again we can ask to find all such examples of non-general type.
   \item Even more generally, let $K$ be a totally real field of degree $d$ and $Q$ a division quaternion algebra over $K$, split at
   $n\le d$ infinite places. The group $\Gamma=\Gamma_{\OO}$ and groups commensurable with $\Gamma$ act on the product $\HH^n$ and the 
   quotients $X_{\Gamma}$ give rise to projective varieties with quotient singularities only. The general question is to determine the Kodaira dimension of smooth models of $X_{\Gamma}$. Methods based on a generalisation of Tsuyumine's approach to the same question for Hilbert modular varieties \cite{Tsuyumine85} show that a smooth model of
$X_{\Gamma}$ for a totally indefinite division quaternion algebra is of general type for $n>6$. This question will be treated in a future paper.
\end{enumerate}
\end{question}



\bibliographystyle{amsplain}
\bibliography{Shimura}

\medskip

{\footnotesize
\author{Amir D\v{z}ambi\'c, Zeynab Ebrahimi}
\address{Mathematisches Seminar, Christian-Albrechts-Universität,
  Heinrich-Hecht-Platz 6, 24118 Kiel, Germany}
\email{dzambic@math.uni-kiel.de}, \email{ebrahimi@math.uni-kiel.de}}
\end{document}